\documentclass[11pt,a4paper]{amsart}
\usepackage[T1]{fontenc}
\usepackage[utf8]{inputenc}
\usepackage{lmodern}
\usepackage{amsmath,amssymb,amsthm,mathrsfs}
\usepackage{marvosym,esint,paralist,enumitem}
\usepackage{graphicx,epsfig,epstopdf}
\usepackage[colorlinks=true,urlcolor=blue,citecolor=blue,linkcolor=blue]{hyperref}
\usepackage{tikz,pgfplots}
\usetikzlibrary{arrows.meta,calc}
\allowdisplaybreaks

\newtheorem{theorem}{Theorem}[section]
\newtheorem{lemma}[theorem]{Lemma}
\newtheorem{proposition}[theorem]{Proposition}

{\theoremstyle{definition}
\newtheorem{definition}[theorem]{Definition}

\newtheorem{remark}[theorem]{Remark}
}
\numberwithin{equation}{section}

\def\D{\nabla}
\newcommand{\abs}[1]{\left\vert#1\right\vert}
\newcommand{\RR}{\mathbb{R}}

\newcommand{\NN}{\mathbb{N}}

\newcommand{\norm}[1]{\left\Vert#1\right\Vert}
\newcommand{\XX}{W^{1,k+1}\left(B,\abs{x}^{1-k}\right)}
\newcommand{\XXZ}{W_0^{1,k+1}\left(B,\abs{x}^{1-k}\right)}

\newcommand{\XSZ}{\Phi_0^{k,\sigma}\left(B\right)}
\newcommand{\XZ}{\Phi^{k,\sigma}\left(B\right)}
\def\Xint#1{\mathchoice
 {\XXint\displaystyle\textstyle{#1}}%
 {\XXint\textstyle\scriptstyle{#1}}%
 {\XXint\scriptstyle\scriptscriptstyle{#1}}%
 {\XXint\scriptscriptstyle\scriptscriptstyle{#1}}%
 \int}
\def\XXint#1#2#3{{\setbox0=\hbox{$#1{#2#3}{\int}$ }
  \vcenter{\hbox{$#2#3$ }}\kern-.6\wd0}}

\def\dashint{\Xint-}

\title[Semistable solutions to Hessian Liouville--Gelfand equations]{On semistable solutions to a $k$-Hessian Liouville--Gelfand equation}
\author{Miguel Angel Navarro}
\address{Department of Mathematics, Universidad de Le\'on, 24071 Le\'on, Spain}
\email{mnavb@unileon.es}
\author{Justino S\'anchez}
\address{Departamento de Matem\'{a}ticas, Universidad de La Serena, Avda. Juan Cisternas 1200, La Serena, Chile}
\email{jsanchez@userena.cl}
\thanks{The second author is supported by ANID Fondecyt Grant Number 1221928, Chile.}
\thanks{Corresponding author: Miguel Angel Navarro.}

\begin{document}

\begin{abstract}
We study semistable radial solutions to the equation\\
$S_k\left(D^2u\right)=\lambda\abs{x}^{\sigma}e^{-u}$ in the unit ball of $\RR^n$, $n>2k$. Here
$S_k\left(D^2 u\right)$ denotes the $k$-Hessian operator of $u$, $\lambda>0$ is a parameter, and $\sigma>-2k$. Using a definition of semistability in the setting of $k$-Hessian equations, we study semistable solutions, including the extremal solution. For this class of solutions and their derivatives, we obtain sharp pointwise estimates and regularity results.
\end{abstract}
\maketitle

\par\smallskip
\noindent{\footnotesize
This manuscript is distributed under the Creative Commons
Attribution-NonCommercial-NoDerivatives 4.0 International License
(\href{https://creativecommons.org/licenses/by-nc-nd/4.0/}{CC BY-NC-ND 4.0}),
in accordance with the rights retained by the authors in the
publication agreement. The article was published in
\emph{Discrete and Continuous Dynamical Systems},
\href{https://doi.org/10.3934/dcds.2026.105544}{DOI: 10.3934/dcds.2026.105544}.\par}
\smallskip
\section{Introduction and main results}

Let $B$ be the unit ball of $\RR^n,\; n>2k,\; \lambda>0$, and $\sigma>-2k$. We consider an elliptic equation involving an exponential nonlinearity with weight
\begin{equation}\label{Gelwei}
S_k\left(D^2u\right)=\lambda\abs{x}^{\sigma}e^{-u}\;\;\text{in}\;\; B
\end{equation}
and the associated Dirichlet problem

\begin{equation}\label{eq:main}
\left\lbrace \begin{array}{rcll}
S_k\left(D^2 u\right)&=&\lambda \abs{x}^{\sigma} e^{-u}&\text{in }B,\\
u&=&0&\text{on }\;\partial B,
\end{array}\right.
\refstepcounter{equation}
\tag{$P_{\lambda}$}
\end{equation}
where $S_k\left(D^2 u\right)$ is the $k$-Hessian operator of $u$, that is, the elementary symmetric function of order $k$ of the eigenvalues of $D^2 u$. When restricted to so-called $k$-admissible solutions, these equations are elliptic and their solutions enjoy properties similar to those of solutions to semilinear equations involving the Laplacian.

Relevant examples of $k$-Hessian operators are the Laplace operator\\
$S_1\left(D^2 u\right)=\Delta u$ if $k = 1$, the operator $S_2\left(D^2 u\right)=\frac{1}{2}\left((\Delta u)^2-\abs{D^2u}^2\right)$ if $k=2$, and the Monge-Amp\`{e}re operator $S_n\left(D^2 u\right)=\text{det}\left(D^2 u\right)$ if $k = n$. In recent years equations involving the $k$-Hessian operator have been the subject of several investigations; we refer for instance to \cite{OOUb19, MiSV19, NaSa21, WaLe19}. Of course, when $k=1, n=3$, and $\sigma=0$, \eqref{eq:main} reduces to the well-known Liouville-Gelfand equation posed on the unit ball of $\RR^n$ \cite{Gelfand63}. We refer readers to the pioneering work \cite{JoLu73} for a complete characterization of the structure of radial solutions for all $n$; also see \cite{JaSc02} for a generalization of these results.

In this paper, we study radially symmetric solutions which are semistable in an appropriate sense for problem \eqref{eq:main}, where $\lambda>0$ is a parameter and $\sigma>-2k$. We then study the stability properties of such solutions. In the semilinear case ($k=1$), there is an extensive literature on the subject, including the survey \cite{Cabre17} on boundedness of stable solutions to semilinear elliptic equations and the book \cite{Dupaigne11} on stable solutions of elliptic PDEs. However, to our knowledge, there are few results concerning the general case, that is, when $2\leq k\leq n$, even in the radial case. See, e.g., \cite{NaSa20,WaLe19}.

We present some fundamental concepts and properties for the $k$-Hessian operators.
For $k=1,\ldots,n$, let $\gamma_k:\RR^n\rightarrow \RR$ be the $k$th elementary symmetric function on $\RR^n$ and let $\Gamma_k$ be the set
\begin{equation*}
\Gamma_k=\{\Lambda=\left(\lambda_1,\ldots,\lambda_n\right)\in\RR^n: \gamma_1(\Lambda)>0,\ldots,\gamma_k(\Lambda)>0\}.
\end{equation*}

For a function $u\in C^2(\Omega)$ defined on a bounded, open, and smooth domain $\Omega$ in $\RR^n$, the {\it $k$-Hessian operator} $S_k\left(D^2 u\right)$ is defined by
$
S_k\left(D^2u\right)=\gamma_k\left(\Lambda\left(D^2u\right)\right),
$
where $\Lambda\left(D^2u\right)$ is the vector of eigenvalues of $D^2u$. Equivalently, $S_k\left(D^2u\right)$ is the sum of the $k$th principal minors of the Hessian matrix. See, e.g., \cite{Wang94,Wang09}. This operator is fully nonlinear when $k\geq 2$, but it is not elliptic in the whole space $C^2(\Omega)$. In \cite{CaNS85} Caffarelli et al. consider the class of functions
\begin{equation*}
\Phi^k\left(\Omega\right)=\left\lbrace u\in C^2\left(\Omega\right)\cap C\left(\overline{\Omega}\right): \Lambda\left(D^2u\right)\in\Gamma_i,\, i=1,\ldots,k\right\rbrace .
\end{equation*}

The functions in $\Phi^k\left(\Omega\right)$ are called $k$-{\it admissible} or $k$-{\it convex functions}. Furthermore, $S_k\left(D^2u\right)$ is elliptic in the class of $k$-convex functions. This means that $\frac{\partial S_k\left(D^2 u\right)}{\partial u_{ij}}\xi_i\xi_j>0$ for all $\xi\neq 0$ when $\Lambda\left(D^2u\right)\in\Gamma_k$. Denote by $\Phi_0^k\left(\Omega\right)$ the set of functions in $\Phi^k\left(\Omega\right)$ that vanish on the boundary $\partial\Omega$. An interesting property of the functions in $\Phi_0^k\left(\Omega\right)$ is that they are negative in $\Omega$. If $k\geq 2$,  a $C^2$ domain $\Omega$ is called $(k-1)$-{\it convex} if its boundary $\partial\Omega$ satisfies the condition $S_{k-1}(\kappa)\geq c_0>0$ for some positive constant $c_0$, where $\kappa=(\kappa_1,\ldots,\kappa_{n-1})$ denotes the principal curvatures of $\partial\Omega$ relative to the interior normal. We recall that every ball is $(k-1)$-convex. Moreover, the $k$-Hessian operator has a divergence structure (see for instance \cite{Wang94}). Applications in the study of $k$-Hessian equations can be found in \cite{Wang09}.

From now on we consider $\Omega=B$. We need to introduce an admissible class suitable for bounded classical solutions, as well as for weak or singular solutions. Although the standard class $\Phi^k(B)$ is the natural framework for classical solutions that are continuous at the origin, the extremal profile may be singular at $0$, even when $\sigma\geq0$. For this reason, the class $\Phi^{k,\sigma}(B)$ below is formulated on the punctured ball $B\setminus\{0\}$ for every $\sigma>-2k$. We also include a weighted comparison inequality, in the spirit of the Newton-Maclaurin inequalities, adapted to the estimates used in this work and compatible with the possible singular behavior at the origin. See Lemma \ref{lem:peso_implica_Gammak} in Appendix A for details.

\begin{definition}\label{Fiksigma}
Let $\sigma>-2k$. We say that $u\in\Phi^{k,\sigma}(B)$ if
\begin{equation*}
u\in C^{2}(B\setminus\{0\})
\cap C(\overline{B}\setminus\{0\})
\cap \XX,
\end{equation*}
\begin{equation*}
\Lambda(D^{2}u(x))\in\Gamma_k,
\;\text{for all }x\in B\setminus\{0\},
\end{equation*}
and, for $j=1,\ldots,k$,
\begin{equation}\label{weightineq}
	\abs{x}^{2j}
	\left(
	S_j(D^2 u(x))
	-
	c_{n,j,k}S_k(D^2 u(x))^{\frac{j}{k}}
	\right)
	\ge 0,
	\;\text{for all }x\in B,
\end{equation}
	where
	\begin{equation*}
		c_{n,j,k}
		=
		\frac{c_{n,j}}{c_{n,k}^{\frac{j}{k}}},
	\end{equation*}
	and
	\begin{equation*}
		c_{n,j}
		=
		\begin{cases}
			\dfrac{\binom{n}{j}}{n}
			& \text{in the radial setting},\\[0.5em]
			\binom{n}{j}
			& \text{in the general case}.
		\end{cases}
	\end{equation*}
\end{definition}

The choice of the constants in the general setting is justified by the classical
Newton-Maclaurin inequality, as we explain next.

\begin{remark}\label{rmk:newton_maclaurin_constants}
	The constants in the general non-radial case are determined by the
	Newton-Maclaurin inequalities. More precisely, for any symmetric matrix
	with eigenvalues
	\[
	\Lambda=(\lambda_1,\ldots,\lambda_n)\in\Gamma_k,
	\]
	one has
	\begin{equation*}
		\left(
		\frac{S_j(\Lambda)}{\binom{n}{j}}
		\right)^{\frac{1}{j}}
		\ge
		\left(
		\frac{S_k(\Lambda)}{\binom{n}{k}}
		\right)^{\frac{1}{k}},
		\;\text{for }j=1,\ldots,k.
	\end{equation*}
	
	Equivalently,
	\begin{equation*}
		S_j(\Lambda)
		\ge
		\frac{\binom{n}{j}}{\binom{n}{k}^{\frac{j}{k}}}
		S_k(\Lambda)^{\frac{j}{k}}.
	\end{equation*}
	
	This justifies the choice
	\[
	c_{n,j}=\binom{n}{j}
	\]
	in the non-radial setting, whereas the normalization
	\[
	c_{n,j}=\frac{\binom{n}{j}}{n}
	\]
	arises from the explicit formula for $S_j(D^2u)$ in the radial case.
	A discussion of these inequalities in the general setting can be found in
	\cite{Wang94}.
\end{remark}

\begin{remark}\label{rmk:weighted_admissibility}
	The weighted comparison \eqref{weightineq} is part of the admissibility
	condition. Away from the origin, the factor $\abs{x}^{2j}$ is strictly
	positive, so \eqref{weightineq} is equivalent to the Newton-Maclaurin-type
	inequality
	\[
	S_j(D^2u)
	\ge
	c_{n,j,k}S_k(D^2u)^{\frac{j}{k}}.
	\]
	
	The weighted form is used in order to include the possible singular behavior
	at the isolated point $0$. In particular, it is compatible with singular
	radial profiles such as
	\[
	\tilde u(x)=(2k+\sigma)\log\abs{x},
	\]
	which fail to be continuous at the origin but still belong to the
	weighted Sobolev class $\XX$.
	
	The constants $c_{n,j,k}$ are chosen so that the condition agrees with the
	classical Newton-Maclaurin inequalities in the general case and with the
	normalization naturally arising from the radial formula for $S_j(D^2u)$.
\end{remark}

We keep the term {\it admissible} for functions in
$\Phi^{k,\sigma}(B)$. We also denote by $\Phi_0^{k,\sigma}(B)$ the set of
functions in $\Phi^{k,\sigma}(B)$ that vanish on the boundary $\partial B$ of
$B$. Notice that this convention does not impose continuity at the isolated
point $0$. The boundary condition is still imposed in the classical sense on
$\partial B$, which does not contain the singular point.

Let us introduce the class of solutions with which we shall be concerned.

\begin{definition}\label{def:solutiongen}	
	We say that
	\begin{enumerate}[label=$\roman*)$]
		
		\item A function $u\in\XSZ$ is a {\it classical solution} of
		\eqref{eq:main} if
		\begin{equation*}
			u\in C(\overline B)
		\end{equation*}
		and the equation in \eqref{eq:main} is satisfied pointwise in
		$B\setminus\{0\}$.
		
		\item A function $u\in\XSZ$ is a {\it weak solution} of
		\eqref{eq:main} if
		\begin{equation*}
			u\in L^{k+1}(B),
		\end{equation*}
		\begin{equation*}
			\int_{B}
			\left\lbrace
			\sum_{i,j=1}^{n}
			u_i u_j S_k^{ij}\left(D^2u\right)
			\right\rbrace
			<+\infty,
		\end{equation*}
		\begin{equation*}
			\abs{\cdot}^{\sigma}e^{-u(\cdot)}\in L^1(B),
		\end{equation*}
		and
		\begin{equation*}
			\int_{B}
			\left\lbrace
			\frac{1}{k}
			\sum_{i,j=1}^{n}
			u_i\varphi_j S_k^{ij}\left(D^2u\right)
			+
			\lambda\abs{x}^{\sigma}e^{-u}\varphi
			\right\rbrace
			=0,
		\end{equation*}
		for all $\varphi\in C_c^1(B)$, where
		\begin{equation*}
			S_k^{ij}\left(D^2u\right)
			=
			\frac{\partial}{\partial u_{ij}}S_k\left(D^2u\right).
		\end{equation*}
		
	\end{enumerate}
\end{definition}

\begin{remark}\label{rem:weak_space_origin}
	The definition of a weak solution does not require continuity at the singular
	point $0$. This is essential in order to include extremal or singular
	profiles such as
	\begin{equation*}
		\tilde{u}(x)=(2k+\sigma)\log\abs{x},
	\end{equation*}
	which, in this case, satisfy
	\[
	\tilde{u}(x)\to-\infty
	\;\text{as }\abs{x}\to0^+.
	\]
	
	The boundary condition is imposed on $\partial B$, and the isolated singular
	point does not belong to $\partial B$.
\end{remark}

Now let us define the notions of subsolution and supersolution.
\begin{definition}\label{def:subsup} 	
	A function $u\in\XSZ$ is called a {\it subsolution} (respectively, a {\it supersolution}) of \eqref{eq:main} if
	\begin{equation*}
		\left\lbrace \begin{array}{rcll}
			S_k\left(D^2 u\right)&\ge(\text{respectively, } \le)&\lambda\abs{x}^{\sigma} e^{-u}&\text{in }B\setminus\{0\},\\
			u&\le(\text{respectively, } \ge)&0&\text{on }\;\partial B.
		\end{array}\right.
	\end{equation*}
\end{definition}

We now recall the following definition from \cite{SaVe16}.
\begin{definition}
We say that a function $v$ is a {\it maximal} solution of \eqref{eq:main} if $v$ is a solution of \eqref{eq:main} and, for each subsolution $u$ of \eqref{eq:main}, we have $u\leq v$.
\end{definition}

In order to state our results, we need the following definition. 
\begin{definition}\label{stable} We say that a classical or weak solution $u$ of
\eqref{eq:main} is {\it semistable} if
	
\begin{equation}\label{eq:matchalQgen}
\mathcal{Q}_u(\varphi)=\int_{B}{\left\lbrace\sum{\varphi_i\varphi_jS_k^{ij}\left(D^2u\right)}-\lambda\abs{x}^\sigma e^{-u}\varphi^2\right\rbrace }\geq 0,\;\;\forall \varphi\in C_c^1\left(B\right).
\end{equation}		
\end{definition}

Formally speaking, the above expression is the second variation of the Hessian functional associated with \eqref{eq:main}
\begin{equation}\label{eq:energyfunctionalgen}
J(u)=\frac{1}{k(k+1)}\int_{B}\sum{u_iu_jS_k^{ij}\left(D^2 u\right)}-\lambda\int_{B}{\abs{x}^{\sigma}\left(e^{-u}-1\right) },\,\forall u\in\XSZ.
\end{equation}

In this sense, Definition \ref{stable}
is a natural extension of the semilinear case to the framework of the $k$-Hessian operator. Moreover, when $k=1$ and $\sigma=0$, the quadratic form $\mathcal{Q}_u$ reduces to
\begin{equation*}
\mathcal{Q}_u(\xi)=\int_{B}{\left\lbrace |\nabla\xi|^2-\lambda e^{-u}\xi^2\right\rbrace }\geq 0\; \text{ for all }\; \xi\in C_c^1(B),
\end{equation*}
which coincides with the well-known quadratic form used to define stability in the case of the classical Gelfand equation. See \cite[Definition 1.1.2]{Dupaigne11}.

Now we recall the radial version of the $k$-Hessian operator.
The $k$-Hessian operator, when it acts on radially symmetric $C^2$ functions $u$, can be written as
\begin{equation*}
S_k\left(D^2 u\right)=c_{n,k}\left(\frac{u'}{r}\right)^{k-1}\left(n\left(\frac{u'}{r}\right)+k\left(u''-\frac{u'}{r}\right)\right)=c_{n,k}\,r^{1-n}\left (r^{n-k}(u')^k\right )',
\end{equation*}
where $r=\abs{x}, \,x\in\RR^n\setminus\{0\}$, and $c_{n,k}$ is the same constant that appears at the end of Definition \ref{Fiksigma}.

To conclude this section, we state our main results.

\begin{proposition}\label{prop:essent0}
	Let $n>2k$, $\sigma>-2k$, and let $u\in\XX$ be a semistable radial solution of problem \eqref{eq:main}.
	Then
	\begin{equation}\label{ineq:du}
		u'(r)\le Cr^{-1}, \forall r\in(0,1],
	\end{equation}
	where $C$ is a constant independent of $\lambda$.
\end{proposition}

\begin{theorem}\label{thm:exist}
Let $n>2k$ and $\sigma>-2k$. There exists $\lambda^*>0$ such that problem \eqref{eq:main} admits a classical semistable solution for $\lambda\in (0,\lambda^*)$, at least one possibly unbounded weak solution for $\lambda=\lambda^*$, and no classical solutions for all $\lambda>\lambda^*$. Additionally, the pointwise limit
\[
\lim\limits_{\lambda\uparrow\lambda^{\ast}} u_{\lambda}=u^{\ast}\in\XXZ
\]
is a semistable weak solution of $(${\hyperref[eq:main]{$P_{\lambda^{\ast}}$}}$)$, called the extremal solution.
\end{theorem}

\begin{theorem}\label{thm:semiandext}
Let $\sigma>-2k$. We have
\begin{enumerate}[label=$\roman*)$]
\item \label{thm:semiandext-i} If
\begin{equation*}
2k<n<2k+\frac{4\sigma}{k}+8,
\end{equation*}
then
\begin{equation*}
-u^{\ast}(r)\leq C(1-r),\,\forall r\in[0,1],
\end{equation*}
where $C$ is a positive constant.
\item \label{thm:semiandext-ii} If $n\geq2k+\frac{4\sigma}{k}+8$, then
\begin{equation*}
\lambda^{\ast}=c_{n,k}(2k+\sigma)^k(n-2k)\text{ and }u^{\ast}(r)=(2k+\sigma)\log r,\,\forall r\in(0,1].
\end{equation*}		
\end{enumerate}	
\end{theorem}

Note that the restriction $\sigma>-2k$ is necessary in view of \eqref{ineq:lemms2k} of Lemma \ref{lem:exist} below. Also see Lemma \ref{lem:nonexist} in Appendix A for a fully nonradial version.

The paper is structured as follows. Section 2 is devoted to the proof of our main results. This is achieved through a series of lemmas and propositions. Appendix A appears before the list of references. There, using phase plane analysis, we describe the structure of the set of radial solutions. Furthermore, we explain why the condition $\sigma>-2k$ is needed. Finally, in the last part of the appendix, we show that the weighted condition on the set $\Phi^{k,\sigma}(B)$, introduced in Definition \ref{Fiksigma}, implies that the eigenvalue vector belongs to the closure of the cone $\Gamma_k$. We end by proving a comparison principle for $k$-admissible solutions with an isolated singularity.

\section{Proof of the main results}

\subsection{Classical or weak radial solutions}
Let $u\in\XX$ be a radial function. From \cite[Remark 3]{NaSa20} we have that $u$ is a continuous function on $[\delta, 1]$ for any $\delta\in(0,1)$,
\begin{equation}\label{ineq:sobo}
\abs{u(1)}\leq C_1\norm{u}_{\XX}\text{ and }\norm{u}_{L^{\infty}(B\setminus\overline{B_\delta})}\leq C_2\norm{u}_{\XX},
\end{equation}
for some constant $C_1$ depending only on $n$ and $k$ (respectively, $C_2$ depending only on $n$, $k$, and $\delta$).

Also, if $u$ is a solution of \eqref{eq:main} such that $u'(r)>0$ (this is actually the case by Lemma \ref{lem:claim} below) for all $r\in(0,1]$, $u\in C_{loc}^{2,\beta}\left(\overline{B}\setminus\{0\}\right)$ for some $\beta\in(0,1)$.

The following lemma indicates that any radial solution of \eqref{eq:main} must be negative and strictly increasing.
\begin{lemma}\label{lem:claim}
Let $u\in\Phi_0^{k,\sigma}\left(B\right)$ be a radial solution of \eqref{eq:main}. Then $u\leq 0$ and $u'>0$ in $(0,1]$.
\end{lemma}

\begin{proof}
Note that $u\leq 0$ in $(0,1]$ follows from the maximum principle.
On the other hand, suppose for contradiction that $u'(r_0)=0$ for some $r_0\in(0,1]$.
Then by the equation in \eqref{eq:main}, we have
\begin{equation}\label{eq:sigdu}
\begin{split}
-r^{n-k}(u'(r))^k&=\frac{\lambda}{c_{n,k}}\int_r^{r_0}{s^{n+\sigma-1}e^{-u(s)}ds}>0,\;\forall r\in(0,r_0].
\end{split}
\end{equation}

On the other hand, for $r\in(0,r_0]$, we obtain
\begin{equation*}
\begin{split}
0<-r^{n-k}(u'(r))^k&\leq\frac{\int_{r/2}^{r}{\left(-t^{n-k-1}(u'(t))^k\right)dt}}{\log 2}\\
&\leq\frac{\left(\int_{r/2}^{r}{t^{n-2k-1}dt}\right)^{\frac{1}{k+1}}\left(\int_{r/2}^{r}{t^{n-k}\abs{u'(t)}^{k+1}dt}\right)^{\frac{k}{k+1}}}{\log 2}\\
&\leq C\norm{\D u}^k_{L^{k+1}\left(B,\abs{x}^{1-k}\right)}r^{\frac{n-2k}{k+1}},
\end{split}
\end{equation*}
where $C>0$ depends only on $n$ and $k$. Since $n>2k$, we deduce that
\begin{equation*}
\lim\limits_{r\to0}{r^{n-k}(u')^k}=0,
\end{equation*}
which contradicts \eqref{eq:sigdu}. Then either $u'<0$ or $u'>0$ in $(0,1]$.

If $u'<0$ in $(0,1]$, then $u(r)=-\int_r^1{u'(s)ds}>0$ for $r\in (0,1)$. This contradicts the sign of $u$ in $(0,1)$. Therefore, for $n>2k$, any radial solution $u$ of \eqref{eq:main} in $\XX$ satisfies $u\leq 0$ and $u'>0$ in $(0,1]$.
\end{proof}

The following lemma provides several properties of the radial solutions of \eqref{eq:main}. In particular, every continuous solution belongs to $C^1(B)$ for $\sigma>-k$ and to $C^2(B)$ for $\sigma\geq 0$.

\begin{lemma}\label{lem:exist}
Let $n>2k,\; \lambda>0,\; \sigma\in\RR$, and let $u\in\XX$ be a radial solution of \eqref{eq:main}.
 Then
\begin{equation}\label{ineq:lemexit3}
n+\sigma>0,
\end{equation}
\begin{equation}\label{ineq:lemexit4}
\lambda e^{-u(r)}\leq c_{n,k}(n+\sigma)\frac{(u'(r))^{k}}{r^{k+\sigma}},\, \forall r\in (0,1].
\end{equation}
		
In addition,	
\begin{enumerate}[label=$\roman*)$]
\item For any $\alpha\in\RR$ and $\beta\geq 0$,
\begin{equation}\label{ineq:ab}
\alpha-\frac{\beta(2n+\sigma-k)}{k}\leq \frac{\left (r^\alpha(u'(r))^{\beta}\right )'}{r^{\alpha-1}(u'(r))^{\beta}}\\
\leq\alpha+\frac{\beta(2n+\sigma-k)}{k},\,\forall r\in (0,1].
\end{equation}
		
\item \begin{equation}\label{ineq:lemexit0}
C_1 r^{\frac{\sigma}{k}+1}\leq u'(r)\leq C_2\norm{\D u}_{L^{k+1}(B,\abs{x}^{1-k})}r^{\frac{2k-n}{k+1}-1},\,\forall r\in(0,1],
\end{equation}	
where $C_1=\left(\frac{\lambda}{c_{n,k}}\int_{1/2}^1{t^{n+\sigma-1}dt}\right)^{\frac1k}>0$ and $C_2$ is a positive constant depending only on $n$ and $k$.
\item
\begin{equation}\label{ineq:lemms2k}
\sigma>-2k.
\end{equation}	
\item
\begin{equation}\label{ineq:lemminfcotu}
u(r)\geq C+(2k+\sigma)\log r,\,\forall r\in(0,1],
\end{equation}		
where $C$ is a constant depending on $\lambda$, $n$, $k$, and $\sigma$.
\item
\begin{equation}\label{ineq:lemmlns}
\lambda<c_{n,k}(n+\sigma)(2k+\sigma)^k.
\end{equation}
\item If $u\in C\left(B\right)$,	
\begin{equation}\label{ineq:lemms0k}
u\in C^1(B)\Longleftrightarrow \sigma>-k,
\end{equation}		
and
\begin{equation}\label{ineq:lemms0}
u\in C^2(B)\Longleftrightarrow \sigma\geq0.
\end{equation}
\end{enumerate}
\end{lemma}

\begin{remark}\label{rmk:condadmisible}
	As a consequence of Lemma \ref{lem:exist}, radial solutions are $k$-admissible in $B\setminus\{0\}$. We now verify that they also satisfy the weighted comparison condition in Definition \ref{Fiksigma}, and therefore belong to the class of admissible functions $\XZ$.
	For this, let $j=1,\ldots,k$, $n>2k$, $\lambda>0$, $\sigma>-2k$,
	and let $u\in\XX$ be a radial solution of \eqref{eq:main}.
	From the concavity of the function $f(t)=t^{\frac{j}{k}}$ for $j\le k$, we have the inequality
	\begin{equation}\label{eq:conca}
		f(t)\le f(1)+f'(1)(t-1),\, t>0.
	\end{equation}
	
	Since $S_k\left(D^2 u\right)>0$ in $B\setminus\{0\}$ and
	\begin{equation*}
		\frac{S_k\left(D^2 u\right)}{c_{n,k}}=\left (\frac{u'}{r}\right )^k\left(n+k\frac{r\left (\frac{u'}{r}\right )'}{\frac{u'}{r}}\right)>0\Longrightarrow n+k\frac{r\left (\frac{u'}{r}\right )'}{\frac{u'}{r}}>0,
	\end{equation*}
	we can apply inequality \eqref{eq:conca} with $t=n+k\frac{r\left (\frac{u'}{r}\right )'}{\frac{u'}{r}}>0$, obtaining
	
	\begin{equation*}
		\left(n+k\frac{r\left (\frac{u'}{r}\right )'}{\frac{u'}{r}}\right)^{\frac{j}{k}}\leq 1+\frac{j}{k}\left(n+k\frac{r\left (\frac{u'}{r}\right )'}{\frac{u'}{r}}-1\right).
	\end{equation*}
	
	Therefore,
	\begin{equation*}
		\begin{split}
			n+j\frac{r\left (\frac{u'}{r}\right )'}{\frac{u'}{r}}-\left(n+k\frac{r\left (\frac{u'}{r}\right )'}{\frac{u'}{r}}\right)^{\frac{j}{k}}&\geq n+j\frac{r\left (\frac{u'}{r}\right )'}{\frac{u'}{r}}-\frac{j}{k}\left(n+k\frac{r\left (\frac{u'}{r}\right )'}{\frac{u'}{r}}-1\right)-1\\
			&=\frac{\left(k-j\right)\left(n-1\right)}{k}.
		\end{split}
	\end{equation*}
	
	Thus,
	\begin{equation*}
		\begin{split}
			\frac{S_j\left(D^2 u\right)}{c_{n,j}}-\left(\frac{S_k\left(D^2 u\right)}{c_{n,k}}\right)^{\frac{j}{k}}&=r^{1-n}\left(r^{n}\left (\frac{u'}{r}\right )^j\right)'-\left(r^{1-n}\left(r^{n}\left (\frac{u'}{r}\right )^k\right)'\right)^{\frac{j}{k}}\\
			&=\left (\frac{u'}{r}\right )^j\left(n+j\frac{r\left (\frac{u'}{r}\right )'}{\frac{u'}{r}}-\left(n+k\frac{r\left (\frac{u'}{r}\right )'}{\frac{u'}{r}}\right)^{\frac{j}{k}}\right)\\
			&\geq \left (\frac{u'}{r}\right )^j\frac{(k-j)(n-1)}{k}.
		\end{split}
	\end{equation*}	
	
	Hence
	\begin{equation*}
		S_j\left(D^2 u\right)-c_{n,j,k}S_k\left(D^2 u\right)^{\frac{j}{k}}\geq \left (\frac{u'}{r}\right )^j\left(\frac{c_{n,j}(k-j)(n-1)}{k}\right).
	\end{equation*}	
	
	From \eqref{ineq:lemexit0} it follows that $C_3 r^{n+\sigma}\leq r^{n-k}\left(u'(r)\right)^k\leq C_4r^{\frac{n-2k}{k+1}}$ for any $r\in(0,1]$, where $C_3$ and $C_4$ are positive constants. Thus,
	\begin{equation*}
		S_j\left(D^2 u\right)-c_{n,j,k}S_k\left(D^2 u\right)^{\frac{j}{k}}\geq C'_3	r^{\frac{j\sigma}{k}},\,\forall r\in(0,1],
	\end{equation*}
	where
	\begin{equation*}
		C'_3=\frac{c_{n,j}(k-j)(n-1)}{k}C_3.
	\end{equation*}
	
	Since $\sigma>-2k$, the exponent $j\left(\frac{\sigma}{k}+2\right)$ is positive. It follows that
	\begin{equation*}
		r^{2j}
		\left(
		S_j\left(D^2 u\right)
		-
		c_{n,j,k}S_k\left(D^2 u\right)^{\frac{j}{k}}
		\right)
		\geq
		C'_3r^{j\left(\frac{\sigma}{k}+2\right)}
		\geq 0,
		\,\forall r\in[0,1].
	\end{equation*}
	
	Then $\Lambda\left(D^2u\right)\in\Gamma_k$ for any $r\in(0,1]$, and the weighted comparison condition \eqref{weightineq} holds for any $r\in[0,1]$. Hence $u\in\XZ$. In conclusion, $u$ is an admissible solution.
	\end{remark}

We end this subsection with the proof of Lemma \ref{lem:exist}.
\begin{proof}[Proof of Lemma \ref{lem:exist}]
Let $n>2k$ and let $u\in\XX$ be a radial solution of \eqref{eq:main}. From Lemma \ref{lem:claim}, we have $u'(r)>0$ for any $r\in(0,1]$ and $u\leq 0$ in $(0,1]$. Define the function $\Psi(r)=c_{n,k}r^{n-k}\left (u'\left (r\right )\right )^k$ for $r\in(0,1]$. Then $\Psi'(r)=\lambda r^{n+\sigma-1}e^{-u(r)}> 0,\,r\in (0,1]$.	
Fix an arbitrary number $0<r\leq 1/2$. Using H\"older's inequality, we obtain
	
\begin{equation}\label{ineq:prooflemexit0}
\begin{split}
r^{n-k}(u'(r))^k&=\frac{\Psi(r)}{c_{n,k}}\leq\frac{1}{\log 2}\int_r^{2r}{\frac{\Psi(t)t^{-1}}{c_{n,k}}\,dt}\\
&=\frac{1}{\log 2}\int_r^{2r}{t^{n-k-1}(u'(t))^k\,dt}\\
&=\frac{1}{\log 2}\int_r^{2r}{\left(t^{n-k}(u'(t))^{k+1}\right)^{\frac{k}{k+1}}\left(t^{n-2k-1}\right)^{\frac{1}{k+1}}\,dt}\\
&\leq C\norm{\D u}^k_{L^{k+1}(B,\abs{x}^{1-k})}r^{\frac{n-2k}{k+1}},
\end{split}
\end{equation}
where
\begin{equation*}
C=\frac{1}{\omega_n^\frac{k}{k+1}\log 2}\left(\int_1^{2}{t^{n-2k-1}\,dt}\right)^{\frac{1}{k+1}}.
\end{equation*}
	
Integrating the equation in \eqref{eq:main} from $r/2$ to $r$ and using the fact that $u\leq 0$ and $\Psi$ is increasing in $(0,1]$, we deduce
\begin{equation}\label{ineq:prooflemexit1}
\begin{split}
r^{n-k}(u'(r))^{k}&=\frac{\Psi(r)}{c_{n,k}}\geq\int_{r/2}^r{\frac{\Psi'(t)}{c_{n,k}}\,dt}=\left(\frac{\lambda}{c_{n,k}}\right)\int_{r/2}^r{t^{n+\sigma-1}e^{-u(t)}\,dt}\\
&\geq\left(\frac{\lambda}{c_{n,k}}\int_{1/2}^1{t^{n+\sigma-1}dt}\right) r^{n+\sigma},\,\forall r\in(0,1].	
\end{split}
\end{equation}
	
Since $n>2k$, from \eqref{ineq:prooflemexit0}, we get
\begin{equation}\label{eq:Psi0}
\Psi(0)=c_{n,k}\lim_{r\to0}{r^{n-k}(u'(r))^k}=0,
\end{equation}
and \eqref{ineq:lemexit3} follows from \eqref{ineq:prooflemexit1}.
	
Using the function $\Psi$ defined above, we define for $r\in (0,1]$ the function
\begin{equation*}
\xi(r)=(n+\sigma)\Psi\left(r^{\frac1{n+\sigma}}\right).
\end{equation*}
		
It is easy to check that $\xi'(r)=\lambda \exp{\left(-u\left (r^{\frac1{n+\sigma}}\right )\right)}$ for every $r\in (0,1]$. Since $\xi$ is a nonnegative nondecreasing concave function, it follows immediately that	
\begin{equation*}
0\leq\xi'(r)\leq\frac{\xi(r)}{r},\,r\in (0,1],
\end{equation*}
which is equivalent to \eqref{ineq:lemexit4}.
	
Now, from \eqref{eq:main} and \eqref{ineq:lemexit4}, we have
\begin{equation}\label{ineq:d2u}
\begin{split}
\abs{u''(r)}&=\frac{1}{k}\abs{\frac{\lambda r^{\sigma+k-1}e^{-u(r)}}{c_{n,k}(u'(r))^{k-1}}-\frac{(n-k)u'(r)}{r}}\\
&\leq\left(\frac{2n+\sigma-k}{k}\right)\frac{u'(r)}{r}  ,\,\forall r\in (0,1].
\end{split}
\end{equation}
	
Fix $\alpha\in\RR$ and $\beta\geq 0$. Differentiating $\log r^\alpha(u'(r))^{\beta}$ with respect to $r$, we obtain
\begin{equation*}
\frac{\left (r^\alpha(u'(r))^{\beta}\right )'}{r^{\alpha}(u'(r))^{\beta}}=\frac1r\left(\alpha+\beta\left(\frac{ru''(r)}{u'(r)}\right)\right),
\end{equation*}
and from this and \eqref{ineq:d2u}, we deduce \eqref{ineq:ab}.

On the other hand, from \eqref{ineq:prooflemexit0} it follows that
\begin{equation}\label{zerounmedio}
u'(r)\leq C_1\norm{\D u}_{L^{k+1}(B,\abs{x}^{1-k})}r^{\frac{2k-n}{k+1}-1},\;\; r\in (0,1/2],
\end{equation}
where $C_1$ is a positive constant that depends only on $n$ and $k$. Since $\frac{n-2k}{k+1}<3n-2k+\sigma$, we deduce that
\begin{equation*}
r^{3n-2k+\sigma}\leq r^{\frac{n-2k}{k+1}},\,\forall r\in[0,1].
\end{equation*}

Now, choosing $\alpha=-(2n+\sigma-k)$ and $\beta=k$ in \eqref{ineq:ab}, we see that $r^{\alpha}(u'(r))^k$ is decreasing on $(0,1]$. Using this, \eqref{zerounmedio}, and the last inequality, we have
\begin{equation}\label{unmediouno}
\begin{split}
r^{n-k}(u'(r))^k&=r^{n-k-\alpha}\left(r^{\alpha}(u'(r))^k\right)\leq r^{n-k-\alpha}\left((1/2)^{\alpha}(u'(1/2))^k\right)\\
&\leq 2^{-\alpha+\frac{k(n-2k)}{k+1}+k}C_1^k\norm{\D u}^k_{L^{k+1}(B,\abs{x}^{1-k})}r^{\frac{n-2k}{k+1}},\;\; r\in [1/2,1].\\
\end{split}
\end{equation}	

Finally, from \eqref{zerounmedio} and \eqref{unmediouno} we arrive at the right-hand side of \eqref{ineq:lemexit0} with $C_2=2^{\frac{k(n-2k)+(k+1)(2n+\sigma)}{k(k+1)}}C_1$.

From \eqref{ineq:prooflemexit1}, we have
	
\begin{equation*}
u'(r)\geq C_3r^{\frac{\sigma}{k}+1},\,\forall r\in(0,1],
\end{equation*}
where $C_3=\left(\left(\lambda/c_{n,k}\right)\int_{1/2}^1{t^{n+\sigma-1}dt}\right)^{\frac{1}{k}}$. This is the left-hand side of \eqref{ineq:lemexit0}.
	
From \eqref{ineq:lemexit4}, we deduce
\begin{equation*}
\begin{split}
r^{\sigma+k}&\leq \left(\frac{c_{n,k}(n+\sigma)}{\lambda}\right)\left (u'(r)e^{\frac{u(r)}k}\right )^k=\left(\frac{c_{n,k}(n+\sigma)}{\lambda}\right)\left (k\left(e^{\frac{u(r)}k}\right)'\right )^k.
\end{split}
\end{equation*}

Raising the last inequality to the power $\frac{1}{k}$ and integrating from $r_1$ to $r$, where $0<r_1\leq r$, leads to
\begin{equation}\label{expobound}
\begin{split}
e^{\frac{u(r)}{k}}&\geq e^{\frac{u(r)}{k}}-e^{\frac{u(r_1)}{k}}=\int_{r_1}^{r}{\left(e^{\frac{u(s)}k}\right)'ds}\\
&\geq \left(\frac{\lambda}{c_{n,k}(n+\sigma)k^k}\right)^{\frac1k}\int_{r_1}^{r}{s^{\frac{\sigma}{k}+1}ds},\,\forall
r\in(0,1].\\
\end{split}
\end{equation}

Letting $r_1\to0$, we conclude the strict inequality in \eqref{ineq:lemms2k}.

Now we take $r_1=r/2$ in \eqref{expobound} to obtain
\begin{equation*}
e^{u(r)}\geq \left(\frac{\lambda}{c_{n,k}(n+\sigma)k^k}\right)\left(\int_{1/2}^{1}{s^{\frac{\sigma}{k}+1}ds}\right)^kr^{2k+\sigma},\,\forall r\in(0,1],\\
\end{equation*}
and, since $\sigma>-2k$, \eqref{ineq:lemminfcotu} follows immediately.

Taking $r=1$ in \eqref{expobound} and letting $r_1\to0$, we obtain \eqref{ineq:lemmlns}. Now,
let $u\in C\left(B\right)$. From the equation in \eqref{eq:main} and \eqref{eq:Psi0}, the minimum of $u$ is attained at the center of the ball. Thus, $\Psi'(r)\leq \lambda r^{n+\sigma-1}e^{-u(0)}$ for any $r\in (0,1]$. From this, \eqref{eq:Psi0}, and \eqref{ineq:lemexit0}, we deduce
\begin{equation*}
C_3r^{\frac{\sigma}{k}+1}\leq u'(r)\leq C\left(\frac{e^{-u(0)}}{n+\sigma}\right)^{\frac1k} r^{\frac{\sigma}{k}+1},\,\forall r\in(0,1],
\end{equation*}
which, together with \eqref{ineq:d2u}, yields \eqref{ineq:lemms0k} and \eqref{ineq:lemms0}, and the proof is complete.
\end{proof}

\subsection{Semistability}
In this subsection we study the semistability properties of the solutions. In particular, we give the proof of Proposition \ref{prop:essent0}.
\begin{lemma}\label{lem:esential}
A function $u$ is a semistable radial solution of \eqref{Gelwei} if and only if	
\begin{equation}\label{ineq:lemQ}
\mathcal{Q}_u(\xi)=\int_{B}{\left\lbrace kc_{n,k}\abs{x}^{1-k}(u')^{k-1}\xi'^2-\lambda\abs{x}^\sigma e^{-u}\xi^2\right\rbrace }\geq 0,
\end{equation}
for every radially symmetric function $\xi\in C_c^{1}(B)$.
\end{lemma}
\begin{proof}
The proof follows from \cite[Theorem 1.4]{NaSa21} and \cite[Theorem 1.2]{NaSa20} with $g'(u)=-\lambda\abs{x}^{\sigma}e^{-u}$.
\end{proof}

\begin{proof}[Proof of Proposition \ref{prop:essent0}]
Let $n>2k, \sigma>-2k$, and let $u\in\XX$ be a semistable radial solution of problem \eqref{eq:main}. Choosing $\alpha=\frac{\beta(2n+\sigma-k)}{k}$ and $\beta=k-1$ in \eqref{ineq:ab} of Lemma \ref{lem:exist}, we have that $r^\alpha(u')^{k-1}$ is nondecreasing. Using this, the monotonicity of $e^{-u(r)}$, and the semistability of $u$, we have
\begin{equation*}
\begin{split}
\lambda e^{-u(r)}\int_0^r{s^{n+\sigma-1}\xi(s)^2ds}&\leq\lambda\int_0^r{s^{n+\sigma-1}e^{-u(s)}\xi(s)^2ds}\\
&\leq kc_{n,k}\int_0^r{s^{n-k}(u'(s))^{k-1}\xi'(s)^2ds}\\
&\leq kc_{n,k}r^{\alpha}(u'(r))^{k-1}\int_0^r s^{n-k-\alpha}\xi'(s)^2ds,
\end{split}
\end{equation*}
for every $r\in (0,1)$ and every $\xi\in C^1$ with compact support in $(0,r)$.

Taking $\xi(s)=\zeta(\frac{s}{r})$ for $s\in [0,r]$, where $\zeta\in C^1$ is any  function with compact support in $(0,1)$, we obtain
\begin{equation*}
\lambda e^{-u(r)}\leq kc_{n,k}M\frac{(u'(r))^{k-1}}{r^{k+\sigma+1}},\,\forall r\in(0,1],
\end{equation*}
where $M$ is a positive constant independent of $\lambda$.

Since $u$ is a solution of \eqref{eq:main}, the above inequality leads to
\begin{equation*}
\begin{split}
\left(\left(r^{\frac{n}{k}-1}u'(r)\right)^k\right)'&=
\frac{\lambda r^{n+\sigma-1}e^{-u(r)}}{c_{n,k}}\leq kM\left(\frac{u'(r)}{r}\right)^{k-1}r^{n-3}\\
&=kM\left(r^{\frac{n}{k}-1}u'(r)\right)^{k-1}r^{\frac{n}{k}-3},\,\forall r\in(0,1].
\end{split}
\end{equation*}

Therefore,
\begin{equation}\label{ineq:drnk1u}
\left(r^{\frac{n}{k}-1}u'(r)\right)'\leq Mr^{\frac{n}{k}-3},\,\forall r\in(0,1].
\end{equation}

On the other hand, using the second inequality in \eqref{ineq:lemexit0} of Lemma \ref{lem:exist}, we get
\begin{equation*}
r^{\frac{n}{k}-1}u'(r)\leq C_2\norm{\D u}_{L^{k+1}(B,\abs{x}^{1-k})}r^{\frac{n-2k}{k(k+1)}}.
\end{equation*}

Hence
\begin{equation*}
\lim_{r\to0}{r^{\frac{n}{k}-1}u'(r)}=0.
\end{equation*}

Using this, we integrate \eqref{ineq:drnk1u} from $0$ to $r$ to obtain
\begin{equation*}
u'(r)\leq \left(\frac{kM}{n-2k}\right)r^{-1},\,\forall r\in(0,1],
\end{equation*}
and the proof is complete.
\end{proof}

We provide the following general result, which includes the case where $g(u)=\lambda e^{-u}$.
\begin{lemma}\label{essential0}
Let $u\in\XX$ be a negative
nonconstant semistable radial solution of	
\begin{equation}\label{eq:mainesst0}
\left\lbrace \begin{array}{rclll}
S_k\left(D^2u\right)&=&\abs{x}^{\sigma}g(u)&\text{in }\;B,\\
u&=&0&\text{on }\;\partial B,
\end{array}\right.
\end{equation}
where $g$ is a nonnegative $C^1$ function.

Adapting the notion in \cite[Theorem 1.4]{NaSa21}, we say that $u$ is semistable if
\begin{equation}\label{eq:semistable00}
\mathcal{Q}_u(\xi):=\int_{B}{\left\lbrace kc_{n,k}\abs{x}^{1-k}\abs{u'}^{k-1}\abs{\xi'}^2+\abs{x}^{\sigma}g'(u)\xi^2\right\rbrace }\geq 0,
\end{equation}
for every radially symmetric function $\xi\in C^1_c(B\setminus\{0\})$.

Then	
\begin{equation}\label{eq:semistable0}
\begin{split}
\mathcal{Q}_u(u'\eta)&=kc_{n,k}\int_{B}{\left(\frac{u'}{r}\right) ^{k+1}\left\lbrace \left(r^{1-\nu}\left(r^{\nu}\eta\right)'\right)^2-\left(\nu^2+\frac{n}{k}\nu+\frac{n}{k}-1\right)\eta^2\right\rbrace },
\end{split}
\end{equation}
for every radial function $\eta\in C^1_c(B\setminus\{0\})$, where $\nu=(k-1+\sigma)/(k+1)$.
\end{lemma}

\begin{proof}
Let $u\in\XX$ be a semistable radial solution of problem \eqref{eq:mainesst0}. For simplicity we define
\begin{equation}\label{eq:proofesst0lam}
	\lambda_2=\frac{u'}{r},\,\forall r\in(0,1).
\end{equation}

From \eqref{eq:mainesst0} and \eqref{eq:proofesst0lam}, we obtain
\begin{equation*}
	\begin{split}
		c_{n,k}^{-1}g(u)&=r^{1-n-\sigma}\left(r^{n-1}\left(r\lambda_2^k\right)\right)'\\
		&=r^{-\sigma}\left(\frac{(n-1)(r\lambda_2^k)}{r}+\left(r\lambda_2^k\right)'\right).
	\end{split}
\end{equation*}

Differentiating the previous identity with respect to $r$, we obtain
\begin{equation}\label{eq:radeq0}
	\begin{split}
		c_{n,k}^{-1}r^{\sigma}g'(u)u'
		&=-\left(\frac{(\sigma+1)n-1}{r}\right)\lambda_2^k-k\sigma\lambda_2^{k-1}\lambda'_2+\Delta\left(r\lambda_2^k\right),\\
	\end{split}
\end{equation}
where $\Delta(f):=f''+\frac{n-1}{r}f'$ is the radial Laplacian in $\RR^n$.

Next, integrating by parts with $\eta\in C_c^1(B\setminus\{0\})$, we obtain
\begin{equation*}
\begin{split}
	\int_{B}{r\lambda_2^k\lambda_2'\eta^2}
	&=\frac{1}{k+1}\int_{B}{ r\left(\lambda_2^{k+1}\right)'\eta^2}
	=-\frac{1}{k+1}\int_{B}{\lambda_2^{k+1}\left(n\eta^2+r\left(\eta^2\right)'\right)},
\end{split}
\end{equation*}
and
\begin{equation*}
\begin{split}
	\int_{B}{r\Delta\left(r\lambda_2^k\right)\lambda_2\eta^2}
	&=-\int_{B}{\nabla\left(r\lambda_2^k\right)\nabla\left(r\lambda_2\eta^2\right)}\\
	&=-\int_{B}{\left(r\lambda_2^k\right)'\left(r\lambda_2\eta^2\right)'}\\
	&=-k\int_{B}{\lambda_2^{k-1}\left(\abs{\D(r\lambda_2\eta)}^2-\lambda_2^2(r\eta')^2\right)}\\
	&\quad+(k-1)\int_{B}{\left(\lambda_2^{k+1}\eta^2+\lambda_2^{k+1}r\left(\eta^2\right)'+\lambda_2^k\lambda_2'\left(r\eta^2\right)\right)}.
\end{split}
\end{equation*}

Thus,
\begin{equation*}
\begin{split}
	\int_{B}{r\Delta\left(r\lambda_2^k\right)\lambda_2\eta^2}
	&=-k\int_{B}{\lambda_2^{k-1}\left(\abs{\D(u'\eta)}^2-\lambda_2^2(r\eta')^2\right)}\\
	&\quad+\frac{k-1}{k+1}\int_{B}{\lambda_2^{k+1}\left((k+1-n)\eta^2 + kr\left(\eta^2\right)'\right)}.
\end{split}
\end{equation*}

Next, we multiply \eqref{eq:radeq0} by $u'\eta^2$, with $\eta\in C_c^1(B\setminus\{0\})$, and integrate by parts. Using the previous identity, we obtain
\begin{equation*}
\begin{split}
	c_{n,k}^{-1}\int_{B}{r^{\sigma}g'(u)(u'\eta)^2}
	&=-\left((\sigma+1)n-1\right)\int_{B}{\lambda_2^{k+1}\eta^2}-k\sigma\int_{B}{r\lambda_2^{k}\lambda'_2\eta^2}\\
	&\quad +\int_{B}{r\Delta\left(r\lambda_2^k\right)\lambda_2\eta^2}.\\
\end{split}
\end{equation*}

Then
\begin{equation*}
	\begin{split}
		c_{n,k}^{-1}\int_{B}{r^{\sigma}g'(u)(u'\eta)^2}
		&=-k\int_{B}{\lambda_2^{k-1}\abs{\D(u'\eta)}^2}\\
		&\quad+k\int_{B}{\lambda_2^{k+1}\left\lbrace\left(r\eta'\right)^2+\left(\frac{k-1+\sigma}{k+1}\right)r\left(\eta^2\right)'\right\rbrace }\\
		&\quad -k\left(\left(\frac{k-1+\sigma}{k+1}+1\right)\frac{n}{k}-1\right )\int_{B}{\lambda_2^{k+1}\eta^2}.\\
	\end{split}
\end{equation*}

Thus, since $u\in C_{loc}^{2,\beta}\left(\overline{B}\setminus\{0\}\right)$ for some $\beta\in (0,1)$ (see the comments that follow \eqref{ineq:sobo}) and $u'\eta\in C_c^1\left(B\setminus\{0\}\right)$, from \eqref{eq:semistable00} we obtain
\begin{equation*}
	\begin{split}
		c_{n,k}^{-1}\mathcal{Q}_u(u'\eta)
		&=k\int_{B}{\left\lbrace \lambda_2^{k+1}\left(r^{1-\nu}\left(r^{\nu}\eta\right)'\right)^2-\left(\nu^2+\frac{n}{k}\nu+\frac{n}{k}-1\right)\eta^2\right\rbrace },\\
	\end{split}
\end{equation*}
with $\nu=(k-1+\sigma)/(k+1)$, from which \eqref{eq:semistable0} follows immediately.
\end{proof}	

Next, we establish pointwise estimates on the solutions and their first derivatives according to the space dimension.
\begin{lemma}\label{lem:essent1}
Let $n>2k$ and $u\in\XX$ be a semistable radial solution of
\eqref{eq:main}.
Then 	
\begin{enumerate}[label=$\roman*)$]
\item If $2k<n<2k+\frac{4\sigma}{k}+8$,
\begin{equation}\label{ineq:lemessent1}
u'(r)\leq Cr^{\frac{-n+2\sqrt{\left(\frac{2k+\sigma}{k+1}\right)\left(\frac{2k+\sigma}{k+1}+\frac{n}{k}-2\right)}+2\left(\frac{2k+\sigma}{k+1}\right)+2k}{k+1}-1},\, \forall r\in[0,1]
\end{equation}
and
\begin{equation}\label{ineq:lemessent7}
-u(r)\leq C(1-r),\,\forall r\in[0,1].
\end{equation}	
\item If $n\geq 2k+\frac{4\sigma}{k}+8$,
\begin{equation}\label{ineq:lemessent5}
u'(r)\leq Cr^{-1},\,\forall r\in(0,1]
\end{equation}
and
\begin{equation}\label{ineq:lemessent8}
-u(r)\leq -C\log r,\,\forall r\in(0,1],
\end{equation}		
\end{enumerate}
where $C$ is a constant independent of $\lambda$.
\end{lemma}

\begin{proof}
By the semistability of $u$ and applying Lemma~\ref{essential0} with $g(u) = \lambda e^{-u}$, where $\eta$ is replaced by $r\eta$, we obtain	
\begin{equation}\label{ineq:lemessent2}
\int_0^1{t^{n-k}(u'(t))^{k+1}\left\lbrace \left(t^{-\nu}\left(t^{\nu+1}\eta\right)' \right)^2-\left(\nu+1\right)\left(\nu+\frac{n}{k}-1\right)\eta^2\right\rbrace~dt }\geq 0,
\end{equation}
with $\nu=(k-1+\sigma)/(k+1)$.
	
From \eqref{ineq:lemexit0} of Lemma \ref{lem:exist} and a very similar argument to that used in the proof of \cite[Lemma 2.3]{CaCS09}, we deduce that \eqref{ineq:lemessent2} holds for every radial Lipschitz function $\eta$ vanishing on $\partial B$ (but not necessarily vanishing around $0$).
	
Now fix $r\in (0,1/2)$ and consider the test function	
\begin{equation*}
\eta(t)=\begin{cases}
r^{-\nu-1-\sqrt{\left(\nu+1\right)\left(\nu+\frac{n}{k}-1\right)}}&\text{if }0\leq t\leq r,\\
t^{-\nu-1-\sqrt{\left(\nu+1\right)\left(\nu+\frac{n}{k}-1\right)}}&\text{if }r< t\leq 1/2,\\
2^{\nu+2+\sqrt{\left(\nu+1\right)\left(\nu+\frac{n}{k}-1\right)}}(1-t)&\text{if }1/2< t\leq 1.
\end{cases}
\end{equation*}
	
Inequality \eqref{ineq:lemessent2} shows that
\begin{equation}\label{lemmaQ1}
\begin{gathered}
-(\nu+1)\left(\frac{n}{k}-2\right)r^{-2\nu-2-2\sqrt{\left(\nu+1\right)\left(\nu+\frac{n}{k}-1\right)}}\int_0^{r}{t^{n-k}(u'(t))^{k+1}\,dt}+\\
+2^{2\nu+4+2\sqrt{\left(\nu+1\right)\left(\nu+\frac{n}{k}-1\right)}}\int_{1/2}^{1}{w(t)t^{n-k}(u'(t))^{k+1}\,dt}\geq 0,
\end{gathered}
\end{equation}	
where $w$ is the quadratic polynomial
\begin{equation*}
w(t)=\left((\nu+2)(1-t)-1\right)^2-\left(\nu+1\right)\left(\nu+\frac{n}{k}-1\right)(1-t)^2.
\end{equation*}	

Since $n>2k$ and $\sigma>-2k$ (by \eqref{ineq:lemms2k}), it follows that
\begin{equation*}	
(\nu+1)\left(\frac{n}{k}-2\right)=\left(\frac{2k+\sigma}{k+1}\right)\left(\frac{n}{k}-2\right)=\mu\left(\frac{n}{k}-2\right)>0,
\end{equation*}
and from \eqref{ineq:du} of Proposition \ref{prop:essent0}, we have the inequality
\begin{equation*}
\int_{1/2}^1{ t^{n-k}(u'(t))^{k+1}\,dt}\leq C^{k+1}\left(\frac{1-2^{2k-n}}{n-2k}\right).
\end{equation*}
	
Thus, using \eqref{lemmaQ1} and the last two inequalities, we find that	
\begin{equation}\label{ineq:lemessent3}
\int_0^r{ t^{n-k}(u'(t))^{k+1}\,dt}\leq D\,r^{2\nu+2\sqrt{\left(\nu+1\right)\left(\nu+\frac{n}{k}-1\right)}+2},\,\forall r\in(0,1/2],
\end{equation}
where
\begin{equation*}
D=C^{k+1}\left(\frac{1-2^{2k-n}}{n-2k}\right)\left(\frac{2^{2\nu+4+2\sqrt{\left(\nu+1\right)\left(\nu+\frac{n}{k}-1\right)}}\max\limits_{1/2\leq t\leq 1}{\abs{w(t)}}}{(\nu+1)\left(\frac{n}{k}-2\right)}\right)>0.
\end{equation*}

We apply \eqref{ineq:ab} of Lemma \ref{lem:exist} to $u$ with $\alpha=n-k+1$ and $\beta=k+1$. For these values of $\alpha$ and $\beta$, we have that $\theta=\alpha+\beta(2n+\sigma-k)/k>0$. Thus, using \eqref{ineq:du}, \eqref{eq:Psi0}, and \eqref{ineq:lemessent3}, we find that
\begin{equation*}
\begin{split}
r^{n-k+1}(u'(r))^{k+1}&\leq \theta\int_0^r{ t^{n-k}(u'(t))^{k+1}\,dt}\\
&\leq \theta C_1\,r^{2\nu+2\sqrt{\left(\nu+1\right)\left(\nu+\frac{n}{k}-1\right)}+2}.
\end{split}
\end{equation*}
	
Then
\begin{equation}\label{ineq:lemessent4}
\begin{split}
u'(r)&\leq C_2\,r^{\frac{-n+2\nu+2\sqrt{\left(\nu+1\right)\left(\nu+\frac{n}{k}-1\right)}+2(k+1)}{k+1}-1},\,\forall r\in(0,1/2],
\end{split}
\end{equation}
where $C_2=\left(\theta C_1\right)^{\frac{1}{k+1}}$.
	
Now, fix $r\in(1/2,1]$. Using again \eqref{ineq:ab} of Lemma \ref{lem:exist} this time with $\alpha=-(2n+\sigma-k)/k$ and $\beta=1$ and taking into account \eqref{ineq:lemessent4},
we have
\begin{equation*}
\begin{split}
r^{\frac{n}{k+1}+1}u'(r)&=r^{\frac{n}{k+1}-\alpha+1}\left(r^{\alpha}u'(r)\right)\leq r^{\alpha}u'(r)\leq 2^{-\alpha}u'(1/2)\\
&\leq 2^{-\alpha}u'(1/2)\left(2r\right) ^{\frac{2\nu+2\sqrt{\left(\nu+1\right)\left(\nu+\frac{n}{k}-1\right)}+2(k+1)}{k+1}}\\
&\leq C_3\,r^{\frac{2\nu+2\sqrt{\left(\nu+1\right)\left(\nu+\frac{n}{k}-1\right)}+2(k+1)}{k+1}},
\end{split}
\end{equation*}
where $C_3=2^{-\alpha+\frac{n}{k+1}+1}C_2$.
	
Therefore,
\begin{equation}\label{ineq:lemessent6}
u'(r)\leq Cr^{\delta-1},\,\forall r\in(0,1],
\end{equation}
where $C$ is a constant independent of $\lambda$ and $\delta=\delta(n,k,\sigma)$ is defined by
\begin{equation*}
\delta=\frac{-n+2\left(\nu+\sqrt{\left(\frac{\nu+1}{k}\right)\left(k(\nu-1)+n\right)}\right)+2(k+1)}{k+1}.
\end{equation*}
	
Using the elementary equality $2\sqrt{ab}=a+b-(\sqrt{a}-\sqrt{b})^2$ for $a,b\geq 0$, one has
\begin{equation}\label{eq:deltainf}
\begin{split}
\delta&=\frac{(k+1)^2\left(\frac{\nu+1}{k}\right)-\left(\sqrt{k(\nu-1)+n}-\sqrt{\frac{\nu+1}{k}}\right)^2}{k+1}\\
&=\frac{\left(2\left(k+\frac{2(k+1)(\nu+1)}{k}\right)-n\right)\left(k\sqrt{\frac{\nu+1}{k}}+\sqrt{k(\nu-1)+n}\right)}{(k+1)\left((k+2)\sqrt{\frac{\nu+1}{k}}+\sqrt{k(\nu-1)+n}\right)}\\
&=C\left(2k+\frac{4\sigma}{k}+8-n\right),
\end{split}
\end{equation}
where $C$ is a positive constant depending only on $n,k$, and $\sigma$ (recall that $\nu=\frac{k-1+\sigma}{k+1}$).
	
Let $r\in (0,1]$. Integrating \eqref{ineq:lemessent6} from $r$ to 1, we obtain
\begin{equation}\label{unoere}
-u(r)\leq C\int_{r}^1 t^{\delta-1}dt=C\begin{cases}
\frac{1-r^\delta}{\delta}&\text{if } n\neq 2k+\frac{4\sigma}{k}+8,\\
-\log r&\text{if } n= 2k+\frac{4\sigma}{k}+8.
\end{cases}
\end{equation}

Note that
\begin{itemize}
\item If $\alpha\in(0,1]$, then $\frac{d}{d\alpha}\left(1-r^{\alpha}\right) =-r^{\alpha}\log r\geq 0$ for any $r\in (0,1]$. It follows that
\begin{equation*}
1-r^{\alpha}\leq 1-r,\, \forall r\in [0,1].
\end{equation*}
\item If $\alpha>1$, then $1-r^{\alpha}$ is a concave function for $r\geq 0$ and so
\begin{equation*}
1-r^{\alpha}\leq\alpha(1-r),\, \forall r\in [0,1].
\end{equation*}	
		
Therefore, for $\alpha>0$, we obtain
\begin{equation}\label{maxalfa}
\frac{1-r^{\alpha}}{\alpha}\leq\max\left\lbrace 1,\frac1{\alpha}\right\rbrace (1-r),\,\forall r\in[0,1].
\end{equation}	
\end{itemize}	
	
Finally,
\begin{itemize}
	
\item Substituting $\nu=\frac{k-1+\sigma}{k+1}$ in \eqref{eq:deltainf}, we obtain immediately \eqref{ineq:lemessent1} from \eqref{ineq:lemessent6}.
	
\item If $n<2k+\frac{4\sigma}{k}+8$, $\delta>0$ and we obtain \eqref{ineq:lemessent7} from \eqref{unoere} and \eqref{maxalfa}.
	
\item If $n>2k+\frac{4\sigma}{k}+8$, \eqref{ineq:lemessent5} follows directly from \eqref{ineq:du} of Proposition \ref{prop:essent0}.
		
\item If $n=2k+\frac{4\sigma}{k}+8$, \eqref{ineq:lemessent8} follows from \eqref{unoere}.\qedhere
\end{itemize}
\end{proof}

\subsection{Extremal solution}

Now we briefly discuss radial singular solutions of \eqref{eq:main}. It is well known that in the semilinear case ($k=1$) the function
\begin{equation*}
\bar{u}(x) = (2+\sigma)\log\abs{x}
\end{equation*}
is a radial singular solution of \eqref{eq:main} with the corresponding parameter $\lambda=\bar{\lambda}=(2+\sigma)(n-2)$. In the fully nonlinear case ($k\geq 2$) Jacobsen and Schmitt \cite{JaSc02} studied the Liouville-Bratu-Gelfand problem for radial operators. In particular, they proved that, if $n\geq 2k+8$, then
\begin{equation*}
u^{\ast}(x)=2k\log\abs{x} \;\text{ and }\;\lambda^{\ast}=c_{n,k}(2k)^k(n-2k)
\end{equation*}
are the extremal function and the extremal parameter, respectively. We include the binomial coefficient $c_{n,k}$, which does not appear explicitly in \cite{JaSc02}. In the general case $\sigma>-2k$, we have the explicit radial singular solution of $(${\hyperref[eq:main]{$P_{\tilde{\lambda}}$}}$)$
\begin{equation}\label{singularsol}
	\tilde{u}(x)=(2k+\sigma)\log\abs{x},
	\; x\in B\setminus\{0\},
	\; \text{and }\;
	\tilde{\lambda}=c_{n,k}(2k+\sigma)^k(n-2k).
\end{equation}

In the following proposition, we give a sufficient condition for the semistability of $\tilde{u}(x)$ in higher dimensions.
\begin{proposition}\label{stablesing}
Let $n>2k$ and $\sigma>-2k$. Define $\tilde{u}(x)=(2k+\sigma)\log\abs{x}$. Then $\tilde{u}$ is a radial semistable weak solution of $(${\hyperref[eq:main]{$P_{\tilde{\lambda}}$}}$)$ with $\tilde{\lambda}=c_{n,k}(2k+\sigma)^k(n-2k)$ provided that $n\geq 2k+8+\frac{4\sigma}{k}$.
\end{proposition}
\begin{proof}
Consider the Hardy inequality
\begin{equation}\label{Hardyineq}
\left(\frac{n-\beta-2}{2}\right)^2\int_{B}{\abs{x}^{-\beta-2}\xi^2}\leq\int_{B}{\abs{x}^{-\beta}\abs{\D\xi}^2},\,\forall\xi\in C_c^\infty(B).
\end{equation}
This inequality, with best constant $\left((n-\beta-2)/2\right)^2$ for $\beta\leq n-2$, was obtained in \cite[Theorem 2.9]{GhMo11} in a more general setting. By density, inequality \eqref{Hardyineq} also holds for test functions in $C_c^1(B)$.

Let $\beta=2k-2$ in \eqref{Hardyineq}. From \eqref{singularsol}, $\tilde{u}(r)=(2k+\sigma)\log r$ and $\tilde{\lambda}=c_{n,k}(2k+\sigma)^k(n-2k)$. By Lemma \ref{lem:esential}, it is enough to verify that
\begin{equation*}
\begin{split}
\left(\frac{(2k+\sigma)^k(n-2k)}{k}\right)\int_{B}{\abs{x}^{-2k}\xi^2}&=\frac{\tilde{\lambda}}{kc_{n,k}}\int_{B}{\abs{x}^\sigma e^{-\tilde{u}}\xi^2}\\
&\leq \int_{B}{\abs{x}^{1-k}(\tilde{u}')^{k-1}\xi'^2}\\
&=(2k+\sigma)^{k-1}\int_{B}{\abs{x}^{-2k+2}\xi'^2}
\end{split}
\end{equation*}
for every radially symmetric function $\xi\in C_c^1(B)$. Thus, $\tilde{u}$ is semistable whenever
\[
\frac{(2k+\sigma)(n-2k)}{k}
\leq
\left(\frac{n-\beta-2}{2}\right)^2
\]
or, equivalently, if $n\geq 2k+8+\frac{4\sigma}{k}$.
\end{proof}
\begin{remark}

Notice that $\tilde{\lambda}\abs{x}^\sigma e^{-\tilde{u}}=c_{n,k}\left(\frac{k}{4}\right)^k(n-2k)^{k+1}\abs{x}^{-2k}$ in dimension $n=2k+8+\frac{4\sigma}{k}$. Thus, as a consequence of the preceding result, when $k=1$, the stability inequality \eqref{eq:matchalQgen} attains exactly the optimal Hardy constant $\frac{(n-2)^2}{4}$.
\end{remark}
The proofs of the following two results, Proposition \ref{prop:minabs} and Lemma \ref{lemma:radialstable}, are analogous to the proofs of \cite[Proposition 3.10 and Lemma 3.11]{NaSa20}, respectively. We omit the proofs.

\begin{proposition}\label{prop:minabs}
Let $u\in\XSZ$ be a solution of \eqref{eq:main}. Assume that $\underline{u}<\overline{u}$ are negative, bounded, and, respectively, a subsolution and supersolution of \eqref{eq:main}. If $u$ is an absolute minimizer of $J$ (as in \eqref{eq:energyfunctionalgen}) in		
\begin{equation}\label{eq:MsubUsuperU}
M_{\underline{u},\overline{u}}:=\left\lbrace v \in\XSZ:\underline{u}\leq v\leq \overline{u}\right\rbrace,
\end{equation}	
then $u$ is a semistable solution of \eqref{eq:main}. 	
\end{proposition}

\begin{lemma}\label{lemma:radialstable}
If $u\in\XSZ$ is a maximal solution of \eqref{eq:main}, then $u$ is a semistable radial solution.
\end{lemma}
The following lemma is key to establishing the existence of the singular solution.
\begin{lemma}\label{max:solA}
Let $n>2k$, $\sigma>-2k$, and $0<\lambda_0\leq c_{n,k}(n+\sigma)(2k+\sigma)^k$. Assume that there exists an admissible radial solution of $(${\hyperref[eq:main]{$P_{\lambda_0}$}}$)$. Then, for every $\lambda\in (0,\lambda_0)$, problem \eqref{eq:main} has a maximal bounded semistable
radial solution. Moreover, the maximal semistable radial solutions form a decreasing sequence as $\lambda$ increases.
\end{lemma}

\begin{proof}

Let $w\in\XSZ$ be a radial solution of $(${\hyperref[eq:main]{$P_{\lambda_0}$}}$)$ and fix $\lambda\in(0,\lambda_0)$.
We define, for $s\le 0$, the function
\begin{equation*}
	\gamma(s)
	=
	k\log\left(
	1
	-
	\left(\frac{\lambda}{\lambda_0}\right)^{\frac{1}{k}}
	+
	\left(\frac{\lambda}{\lambda_0}\right)^{\frac{1}{k}} e^{\frac{s}{k}}
	\right).
\end{equation*}

A direct computation shows that
\begin{equation*}
	e^{\frac{\gamma(s)-s}{k}}
	=
	\left(
	1
	-
	\left(\frac{\lambda}{\lambda_0}\right)^{\frac{1}{k}}
	\right)e^{-\frac{s}{k}}
	+
	\left(\frac{\lambda}{\lambda_0}\right)^{\frac{1}{k}}\ge 0,
\end{equation*}
and therefore
\begin{equation*}
	\left(\gamma'(s)-1\right)e^{\frac{\gamma(s)-s}{k}}
	=
	-\left(
	1
	-
	\left(\frac{\lambda}{\lambda_0}\right)^{\frac{1}{k}}
	\right)e^{-\frac{s}{k}}\le 0.
\end{equation*}

In particular,
\begin{equation*}
\gamma'(s)=
\left(\frac{\lambda}{\lambda_0}\right)^{\frac{1}{k}}
e^{\frac{s-\gamma(s)}{k}}\ge 0.
\end{equation*}
Consequently, for every $s\le 0$,
\begin{equation*}
	0\le \gamma'(s)\le 1,
	\;
	0\le \gamma''(s)
	=
	\frac{\gamma'(s)\left(1-\gamma'(s)\right)}{k}
	\le
	\frac{1}{4k}.
\end{equation*}

Moreover, integrating $0\le \gamma'(t)\le 1$ from $s$ to $0$ and using that $\gamma(0)=0$, we obtain
\begin{equation*}
	s\le \gamma(s)\le 0,\,\forall s\le 0.
\end{equation*}

Let $j=1,\ldots,k$. From the properties of $\gamma$, we have
\begin{equation}\label{eq:gamma}
	\begin{split}
		S_j\left(D^2\gamma(w)\right)&=
		\gamma'(w)^j
		\left(S_j\left(D^2 w\right)+jc_{n,j}r^{2}\left(\frac{w'}{r}\right)^{j+1}\left(\frac{\gamma''(w)}{\gamma'(w)}\right)\right)
		\\
		&\geq
		\gamma'(w)^jS_j\left(D^2 w\right)\\
		&=
		\left(\frac{\lambda}{\lambda_0}\right)^{\frac{j}{k}}
		e^{\frac{j\left(w-\gamma(w)\right)}{k}}S_j\left(D^2 w\right).
	\end{split}
\end{equation}

Then, choosing $j=k$ and recalling that $w$ is a solution of $(${\hyperref[eq:main]{$P_{\lambda_0}$}}$)$, we get
\begin{equation*}
\begin{aligned}
	S_k\left(D^2\gamma(w)\right)
	&\ge
	\left(\frac{\lambda}{\lambda_0}\right)
	e^{\,w-\gamma(w)} S_k\left(D^2 w\right)=
	\lambda \abs{x}^{\sigma} e^{-\gamma(w)}.
\end{aligned}
\end{equation*}

Therefore, $\gamma(w)$ is a bounded subsolution of \eqref{eq:main}.
Hence, by the method of super- and subsolutions and by
\cite[Theorem 3.3]{Wang94}, there exists a solution
$u\in L^\infty(B)$ of \eqref{eq:main} such that
\begin{equation*}
w \le \gamma(w) \le u \le 0.
\end{equation*}

Before continuing with the proof, we show that the function $\gamma(w)$ satisfies the weighted inequality in \eqref{weightineq}.
We compute
\begin{equation*}	\begin{split}
		\frac{S_j(D^2\gamma(w))}{c_{n,j}}
		&= r^{1-n}\left(r^{n}\left(\frac{(\gamma(w))'}{r}\right)^j\right)' \\
		&= \left(\frac{(\gamma(w))'}{r}\right)^j
		\left(
		n + j\frac{ r\left(\frac{(\gamma(w))'}{r}\right)' }{ \frac{(\gamma(w))'}{r} }
		\right) \\
		&= \gamma'(w)^j \left(\frac{w'}{r}\right)^j
		\left(
		n + j\,\frac{ r\left(\frac{w'}{r}\right)' }{ \frac{w'}{r} }
		+ j\frac{ r w'(1-\gamma'(w)) }{ k }
		\right).
	\end{split}
\end{equation*}

By Lemma~\ref{lem:claim}, $w'>0$ and by \eqref{eq:gamma}, $S_j(D^2\gamma(w))>0$. Thus,
\begin{equation*}
\Lambda(D^{2}\gamma(w)(x))\in\Gamma_k,
\;\text{for all }x\in B\setminus\{0\}.
\end{equation*}
Consequently, we have, by Remark~\ref{rmk:condadmisible} and the properties of $\gamma$, that
\begin{equation*}
	S_j\left(D^2\gamma(w)\right)
	-
	c_{n,j,k}S_k\left(D^2\gamma(w)\right)^{\frac{j}{k}}
	\ge
	\gamma'(w)^j
	\left(\frac{w'}{r}\right)^j
	\left(\frac{c_{n,j}(k-j)(n-1)}{k}\right).
\end{equation*}

From \eqref{ineq:lemexit0} of Lemma \ref{lem:exist}, there exists $C>0$ such that
\begin{equation*}
r^{2j}\left(\frac{w'}{r}\right)^j
\geq
C r^{j\left(\frac{\sigma}{k}+2\right)}
\ge 0,
\, r\in[0,1].
\end{equation*}

Hence, the function $\gamma(w)$ satisfies the weighted inequality
\begin{equation*}
r^{2j}\left(S_j\left(D^2\gamma(w)\right)-c_{n,j,k}S_k\left(D^2\gamma(w)\right)^{\frac{j}{k}}
\right)
\geq
0,
\, r\in[0,1].
\end{equation*}

Now, to prove that \eqref{eq:main} admits a maximal solution, we use a standard monotone iteration argument.
The procedure begins with an explicit solution, the function
\begin{equation*}
	u_1(r)=\left(\frac{\lambda}{c_{n,k}(n+\sigma)}\right)^{\frac{1}{k}}\left(\frac{\sigma}{k}+2\right)^{-1}\left(r^{\frac{\sigma}{k}+2}-1\right),
\end{equation*}
which is the solution of
\begin{equation*}
	\left\lbrace \begin{array}{rclll}
		S_k\left(D^2u_1\right)&=&\lambda\abs{x}^{\sigma}&\text{in }\;B,\\
		u_1&=&0&\text{on }\;\partial B.
	\end{array}\right.
\end{equation*}

Note that $u_1 \in \XX$. This follows from the inequalities
\begin{equation*}
	\begin{split}
		(k+1)\left(\frac{\sigma}{k}+1\right)+n &> (k+1)\left(\frac{\sigma}{k}+2\right)+k-1 > 0.
	\end{split}
\end{equation*}

By Remark~\ref{rmk:condadmisible}, since \(S_{k}\left(D^{2}u_{1}\right)>0\), we have
\begin{equation*}
\begin{split}
S_{j}\left(D^{2}u_{1}\right)-c_{n,j,k}
S_{k}\left(D^{2}u_{1}\right)^{\frac{j}{k}}&\geq\frac{c_{n,j}(k-j)(n-1)}{k}\left(\frac{u_1'}{r}\right)^j\\
&=\frac{c_{n,j}(k-j)(n-1)}{k}\left(\frac{\lambda}{c_{n,k}(n+\sigma)}\right)^{\frac{j}{k}}r^{j\frac{\sigma}{k}}.
\end{split}
\end{equation*}

Therefore, for every $j=1,\ldots,k$, we have
\begin{equation*}
r^{2j}\left(S_{j}\left(D^{2}u_{1}\right)-c_{n,j,k}S_{k}\left(D^{2}u_{1}\right)^{\frac{j}{k}}
\right)\ge 0,\, r\in[0,1]
\end{equation*}
and
\begin{equation*}
\Lambda(D^{2}u_1(x))\in\Gamma_k,
\;\text{for all }x\in B\setminus\{0\}.
\end{equation*}

Hence $u_{1}\in\XSZ$.

Since $S_k(D^2u_1)=\lambda\abs{x}^\sigma\leq\lambda\abs{x}^\sigma e^{-u}=S_k\left(D^2 u\right)$, it follows from Lemma \ref{lem:weak_comp_Sk} that
\begin{equation*}
u\le u_{1}\le 0.
\end{equation*}

Next, we define $u_i$ ($i=2,3,\ldots$) as the solution of
\begin{equation*}
\left\lbrace \begin{array}{rclll}
S_k\left(D^2u_i\right)&=&\lambda\abs{x}^{\sigma}e^{-u_{i-1}}&\text{in }\;B,\\
u_i&=&0&\text{on }\;\partial B.
\end{array}\right.
\end{equation*}

From \( u \leq u_{i-1} \leq 0 \), we have
\begin{equation*}
\lambda \abs{x}^{\sigma} \leq S_{k}\left(D^{2}u_{i}\right) \leq \lambda \abs{x}^{\sigma} e^{-u} = S_{k}\left(D^{2}u\right).
\end{equation*}

We show that, for each $i\geq 1$, the function $u_i$ is admissible.
To this end, we define $\Psi_i(r)$ as the function $\Psi(r)$ introduced in the proof of Lemma~\ref{lem:exist}, with $u$ replaced by $u_i$, namely,
\begin{equation*}
\Psi_{i}(r)=c_{n,k}r^{n} \left( \frac{u_i'(r)}{r} \right)^{k}.
\end{equation*}

Then, by \eqref{ineq:lemexit4} and \eqref{ineq:lemexit0} of Lemma~\ref{lem:exist},
\begin{equation*}
C_{3}r^{\,n + \sigma - 1} \leq \frac{\Psi_{i}(r)}{rc_{n,k}} \leq C_{4}\norm{\nabla u}_{L^{k+1}\left(B,\abs{x}^{\,1-k}\right)}^{k} \, r^{\frac{n - 2k}{k+1} - 1},
\end{equation*}
where \( C_{3}, C_{4} > 0 \).

In particular,
\begin{equation*}
Cr^{n+\sigma}\leq\Psi_{i}(r).
\end{equation*}

Hence \( \Psi_{i}(r) > 0 \) for all \( r \in (0,1] \), and therefore
\begin{equation*}
\left( \frac{u_i'(r)}{r} \right)^{j} \geq C \, r^{j\frac{\sigma}{k}},
\; \text{for all } j =1,\ldots,k.
\end{equation*}

Finally, by Remark~\ref{rmk:condadmisible}, for every \( j =1,\ldots,k \) and all \( r \in [0,1] \),
\begin{equation*}
r^{2j} \left(S_{j}\left(D^{2}u_{i}\right)-c_{n,j,k}S_{k}\left(D^{2}u_{i}\right)^{\frac{j}{k}} \right) \geq 0
\end{equation*}
and
\begin{equation*}
\Lambda(D^{2}u_i(x))\in\Gamma_k,
\;\text{for all }x\in B\setminus\{0\}.
\end{equation*}

Thus, \(u_i\in\XSZ\) for every \(i=1,2,\ldots\), and using Lemma~\ref{lem:weak_comp_Sk} once more, we obtain a decreasing sequence
\begin{equation*}
u\leq\cdots\leq u_{j+1}\leq u_{j}\leq\cdots \leq u_1\leq 0,
\end{equation*}
where \(u_j\in\XSZ\) for every \(j\geq1\).

Passing to the limit, we obtain a solution $u_{\max}\in\XSZ$ of \eqref{eq:main}.
Note that $n+\sigma>0$ and $e^{-u_j}\in L^{\infty}(B)$; hence, the Lebesgue dominated convergence theorem applies.
Moreover, $u_{\max}$ is maximal since the recursive sequence $\{u_j\}$ does not depend on the particular solution $u$.
By Lemma~\ref{lemma:radialstable}, $u_{\max}$ is a radial semistable solution.

Finally, let $\lambda_1<\lambda_2$ and let $u_{\lambda_1},u_{\lambda_2}$ be the maximal solutions of \eqref{eq:main} corresponding to $\lambda_1$ and $\lambda_2$, respectively.
Since $u_{\lambda_2}$ is a subsolution of \eqref{eq:main} with $\lambda=\lambda_1$, the maximality of $u_{\lambda_1}$ yields
\begin{equation*}
u_{\lambda_2}\le u_{\lambda_1}.
\end{equation*}
This completes the proof.
\end{proof}

We are now in a position to prove Theorem \ref{thm:exist} and Theorem \ref{thm:semiandext}.
\begin{proof}[Proof of Theorem \ref{thm:exist}]
Let
\begin{equation*}
\eta(r)=\frac{r^{\frac{\sigma}{k}+2}-1}{\left(c_{n,k}(n+\sigma)\right)^{\frac1k}\left(\frac{\sigma}{k}+2\right)}
\end{equation*}
be the solution of
\begin{equation*}
\left\lbrace \begin{array}{rclll}
S_k\left(D^2\eta\right)&=&\abs{x}^{\sigma}&\text{in }\;B\setminus\{0\},\\
\eta&=&0&\text{on }\;\partial B.
\end{array}\right.
\end{equation*}

It is clear that $\eta(0)\leq\eta\leq 0$. Thus, taking $\lambda<e^{\eta(0)}$, we have
\begin{equation*}
S_k(D^2\eta)=\abs{x}^{\sigma}>\lambda \abs{x}^{\sigma}e^{-\eta(0)}\geq\lambda \abs{x}^{\sigma}e^{-\eta}\text{ in }B\setminus\{0\}.
\end{equation*}	

By \cite[Theorem 3.3]{Wang94}, for every $\lambda\in \left(0,e^{\eta(0)}\right)$ there exists a classical solution $u_{\lambda}\in\XSZ$ of \eqref{eq:main}, which is semistable by Proposition \ref{prop:minabs}. Thus, we may define
\begin{equation}\label{lambda-ast}
\lambda^\ast=\sup\{\lambda>0: \text{ there is a classical solution } u_{\lambda}\in\XSZ \text{ of }\eqref{eq:main}\}.
\end{equation}	

To see that $\lambda^\ast$ is finite, we recall that $S_1\left(D^2 u\right)=\Delta u$ and consider the inequality
\begin{equation}\label{Eq:Nineq}
\abs{x}^2\left(\Delta u-c_{n,1,k}S_k\left(D^2 u\right)^\frac{1}{k}\right)\geq 0\text{ in }B,
\end{equation}
which holds for every $u\in\XZ$.
This inequality follows directly from the definition of $\XSZ$ by taking $j=1$.
Consider now the linear eigenvalue problem
\begin{equation*}
\left\lbrace \begin{array}{rclll}
-\Delta u&=&\mu m_{\sigma,k}(x)\,u&\text{in }\;B,\\
u&=&0&\text{on }\;\partial B,
\end{array}\right.
\end{equation*}
where for $x\in B$, the weight $m_{\sigma,k}$ is defined as
\begin{equation}\label{eq:m}
m_{\sigma,k}(x)=\begin{cases}
\abs{x}^{\frac{\sigma}{k}}&\text{if }\sigma\geq0,\\
1&\text{if }\sigma<0.
\end{cases}
\end{equation}

It is known that this problem has a first eigenvalue, $\mu_{1}=\mu_{1}(m_{\sigma,k})>0$, associated with an eigenfunction $\phi_{1}>0$; see, e.g., \cite[Theorem 0.6]{AmPr93}. It is not difficult to see that there exists a constant $L>0$ such that for every $u<0$, we have
\begin{equation*}
e^{-\frac{u}{k}}\geq\left(\frac{L}{c_{n,1,k}}\right)\abs{u}.
\end{equation*}

Let $\lambda>0$ and let $u\in\XSZ$ be a classical solution of problem \eqref{eq:main}. Then, using \eqref{Eq:Nineq} and the previous inequality, we obtain
\begin{equation*}
\abs{x}^{2k}S_k\left(D^2 u\right)= \lambda\abs{x}^{\sigma+2k}e^{-u}\geq\lambda\abs{x}^{\sigma+2k}\left(\frac{L}{c_{n,1,k}}\right)^k\abs{u}^k\text{ in }B,
\end{equation*}
and using the fact that $\abs{x}^{\frac{-\sigma}{k}}m_{\sigma,k}(x)\leq 1$ for every $x\in B$, we have
\begin{equation*}
\begin{split}
\mu_{1}\int_B{m_{\sigma,k}(x)\left(\phi_{1}\abs{u}\right)}&=\int_B{u(\Delta\phi_{1})}=-\int_{B}{\left(\D u,\D\phi_{1}\right) }\\
&=\int_{B}{\left(\Delta u\right)\phi_{1}}=\int_{B}{\abs{x}^{-2}\left(\abs{x}^2\left(\Delta u\right)\right)\phi_{1}}\\
&\geq c_{n,1,k}\int_{B}{\abs{x}^{-2}\left(\left(\abs{x}^{2k}S_k\left(D^2 u\right)\right)^\frac{1}{k}\right)\phi_{1}}\\
&\geq L\lambda^\frac{1}{k}
\int_B\abs{x}^{\frac{\sigma}{k}}\phi_1\abs{u}\\
&\geq L\lambda^\frac{1}{k}
\int_B m_{\sigma,k}(x)\phi_1\abs{u},
\end{split}
\end{equation*}
which in turn implies that $\lambda\leq\left(\frac{\mu_{1}}{L}\right)^k$. Thus, $\lambda^\ast$ is finite.

Now, let $\lambda\in (0,\lambda^{\ast})$. By the definition of $\lambda^{\ast}$, there exists $\mu$ such that
\[
\lambda<\mu<\lambda^{\ast}
\]
and $(${\hyperref[eq:main]{$P_{\mu}$}}$)$ admits a classical admissible radial solution. Applying Lemma \ref{max:solA} with $\lambda_0=\mu$, we obtain a bounded maximal semistable radial solution $u_\lambda$ of $(${\hyperref[eq:main]{$P_{\lambda}$}}$)$. Therefore, the branch $\lambda\mapsto u_\lambda$ is well defined for $\lambda\in(0,\lambda^{\ast})$, and the pointwise limit $u^{\ast}:=\lim_{\lambda\uparrow\lambda^{\ast}}u_\lambda$ is radially symmetric.
	
On the other hand, from \eqref{ineq:du} of Proposition \ref{prop:essent0}, we have
\begin{equation}\label{ineq:thmext0}
u_{\lambda}'(r)\leq Cr^{-1},\,\forall r\in(0,1],
\end{equation}
where $C$ is a positive constant independent of $\lambda$.
  	
  Then we have
  \begin{itemize}
  \item Since $u_{\lambda}(1)=0$, integrating \eqref{ineq:thmext0} from $r$ to $1$, we have $-u_\lambda(r)\leq -C\log r$ for any $r\in(0,1]$. Thus, using the gamma function, we obtain
  \begin{equation}\label{ineq:thmext1}
  \begin{split}
  \int_0^1{r^{n-1}(-u_{\lambda}(r))^{k+1}dr}&\leq C^{k+1}\int_0^1{r^{n-1}(-\log r)^{k+1}dr}=C^{k+1}\frac{(k+1)!}{n^{k+2}}.
  \end{split}
  \end{equation}
  \item  From \eqref{ineq:thmext0}, we get
  \begin{equation}\label{ineq:thmext2}
  \begin{split}
  \int_0^1{r^{n-k}(u_{\lambda}'(r))^{k+1}dr}&\leq C^{k+1}\int_0^1{r^{n-2k-1}dr}=\frac{C^{k+1}}{n-2k}.
  \end{split}
  \end{equation}
  \item Again using \eqref{ineq:thmext0}, we have
 \begin{equation}\label{ineq:thmext3}
 r^{n-k}(u_{\lambda}'(r))^k\leq C^kr^{n-2k}\leq C^k,\,\forall r\in[0,1],
 \end{equation}  	
and from \eqref{eq:main}, integrating $\lambda r^{n+\sigma-1}e^{-u_{\lambda}(r)}$ from $0$ to $1$, we have
\begin{equation}\label{ineq:thmext4}
\begin{split}
\lambda\int_0^1{r^{n+\sigma-1}e^{-u_{\lambda}(r)}dr}&=\left.r^{n-k}(u_{\lambda}'(r))^k\right|_{r=1}\leq C^k.
\end{split}
\end{equation}  		
\end{itemize}
  	
 Consequently, it follows from \eqref{ineq:thmext1} and \eqref{ineq:thmext2} that $\norm{u_{\lambda}}_{\XX}$ is bounded independently of $\lambda$. Since $u_{\lambda}(1)=0$ and $\abs{x}^{k-1}\in L^{\infty}(B)$, we have that $u_{\lambda}\in W_0^{1,k+1}(B,\abs{x}^{1-k})$. Thus, from \eqref{ineq:thmext3}, \eqref{ineq:thmext4}, and \cite[Steps $3$ and $4$ of Theorem 2.11]{NaSa20}, we conclude that $u^{\ast}\in W_0^{1,k+1}(B,\abs{x}^{1-k})$ is a weak semistable solution of $(${\hyperref[eq:main]{$P_{\lambda^{\ast}}$}}$)$, which proves the theorem.
\end{proof}

\begin{proof}[Proof of Theorem \ref{thm:semiandext}]
Let $2k<n<2k+4\sigma/k+8$. From \eqref{ineq:lemessent7} of Lemma \ref{lem:essent1}, $-u_\lambda(r)\leq C(1-r)$ for any $r\in[0,1]$ and, since the nonnegative constant $C$ does not depend on $\lambda$, as $\lambda\to\lambda^{\ast}$, \ref{thm:semiandext-i} follows.
	
Let $n\geq 2k+4\sigma/k+8$. By Proposition \ref{stablesing}, the singular profile
\[
\tilde{u}(x)=(2k+\sigma)\log\abs{x}
\]
associated with
\[
\tilde{\lambda}=c_{n,k}(2k+\sigma)^k(n-2k)
\]
is semistable. Moreover, $\tilde{u}$ is not a classical solution. It belongs to the weak weighted class and is a weak solution of $(${\hyperref[eq:main]{$P_{\tilde{\lambda}}$}}$)$. Indeed,
\[
\abs{\nabla \tilde{u}(x)}=\frac{2k+\sigma}{\abs{x}},
\]
and therefore
\[
\int_B \abs{\nabla \tilde{u}(x)}^{k+1}\abs{x}^{1-k}\,dx
=\left(2k+\sigma\right)^{k+1}\int_B\abs{x}^{-2k}\,dx<+\infty,
\]
because $n>2k$. Moreover,
\[
\abs{x}^{\sigma}e^{-\tilde{u}(x)}
=
\abs{x}^{-2k}
\in L^1(B).
\]

From Theorem \ref{thm:solext}, part \ref{thm:solextii}, for every $\lambda\in(0,\tilde{\lambda})$ there exists a unique radial solution of $(${\hyperref[eq:main]{$P_{\lambda}$}}$)$ and the radial branch blows up as $\lambda\uparrow\tilde{\lambda}$. Hence $\tilde{\lambda}\leq\lambda^{\ast}$. Conversely, by the construction in the proof of Theorem \ref{thm:exist}, for every $\lambda\in(0,\lambda^{\ast})$ there exists a bounded maximal classical solution. By Lemma \ref{lemma:radialstable}, every maximal solution is a semistable radial solution. The blow-up alternative in Theorem \ref{thm:solext}, part \ref{thm:solextii}, therefore gives $\lambda^{\ast}\leq\tilde{\lambda}$. Consequently,
\[
\lambda^{\ast}=\tilde{\lambda}.
\]
Since $u_\lambda$ is the maximal radial solution and the radial solution is unique for every $\lambda\in(0,\tilde{\lambda})$, the extremal limit coincides with the singular blow-up profile. Thus,
\[
u^{\ast}=\tilde{u},
\]
and \ref{thm:semiandext-ii} follows.
\end{proof}

\section*{Acknowledgments}
The authors sincerely thank the reviewers for their careful reading and constructive comments, which greatly improved the paper's exposition.

\appendix
\renewcommand{\theequation}{\thesection.\arabic{equation}}
\setcounter{equation}{0}

\section{Phase Plane Analysis}
Here we study the structure of the set of radial (increasing) solutions of \eqref{eq:main} in the space $\XSZ$ through a phase plane analysis. We recall that $n>2k$ and $\sigma>-2k$.

\begin{theorem}\label{thm:solext}
Let $n, k\in \NN$ with $n>2k$ and $\tilde{\lambda}(k)
=c_{n,k}(2k+\sigma)^k(n-2k)$.
\begin{enumerate}[label=$\roman*)$]
\item If $2k<n<2k+\frac{4\sigma}{k}+8$, then the radial branch of \eqref{eq:main} has infinitely many turning points around $\tilde{\lambda}(k)$ and it blows up at $\tilde{\lambda}(k)$.
\item \label{thm:solextii} If $n\geq 2k+\frac{4\sigma}{k}+8$, then the radial branch of \eqref{eq:main} is a graph of $\lambda$ and it blows up as $\lambda \uparrow \tilde{\lambda}(k)$. Thus, for each $\lambda\in (0,\tilde{\lambda}(k))$, \eqref{eq:main} has a unique radial solution.
\end{enumerate}
\end{theorem}

\begin{remark}
The statements of Theorem \ref{thm:solext} are well known in the case $k=1$ and $\sigma=0$; see \cite{Gelfand63} for $n=3$ and \cite{JoLu73} for $n\geq 4$. For $k=1$ and $\sigma>0$ see \cite[Proposition E]{Miyamoto15}. In the general case (i.e., $k\geq 2$) statements $i)$ and $ii)$ of Theorem \ref{thm:solext} follow from inequality $(10)$ of \cite{JaSc02} with $\gamma=n-1+\sigma$ and $\alpha=n-k$, but under the condition $\sigma>-k$. For this range of exponents $\sigma$, according to Lemma \ref{lem:exist}, part \eqref{ineq:lemms0k}, the radial solutions are $C^1$ in $B$. This condition of regularity on the solutions was necessary to obtain the results in \cite{JaSc02}. In the range $-2k<\sigma\le -k$, this regularity at the origin is no longer available. The weighted admissibility condition introduced in Definition \ref{Fiksigma} allows us to recover the required comparison and admissibility properties and to extend the analysis down to the sharp threshold $\sigma>-2k$.
\end{remark}

It is easy to see that a symmetry group for the equation in \eqref{eq:main} is $G_\alpha: (x,u)\mapsto (\alpha x, u+(2k+\sigma)\log\alpha)$ for any $\alpha>0$. Thus, the set $(\lambda, u)$ of radial solutions of \eqref{eq:main} may be parametrized by the maximum value of $u$, following \cite{JoLu73} and \cite{NaSu94}. Indeed, every negative radial solution of \eqref{eq:main} can be obtained as a solution of the IVP with a suitable negative constant $A$:
\begin{equation}\label{IVPA}
	\left\lbrace \begin{array}{rcll}
		c_{n,k}r^{1-n}\left(r^{n-k}(u'(r))^k \right)'&=&\lambda r^\sigma e^{-u},&r>0,\\
		u(0)&=&A.&
	\end{array}\right.
\end{equation}

Note that we are omitting the condition $u'(0)=0$, which we obtain automatically provided the solution is sufficiently regular.

Introducing a variation of the so-called Emden-Fowler transformation used in \cite{JoLu73} in the form
\begin{equation}\label{Emdentrans}
u(r)=w(t)+(2k+\sigma)t+A\; \text{ and}\; r=\left(\frac{\tilde{\lambda}(k)}{\lambda e^{-A}}\right)^{\frac{1}{2k+\sigma}}e^t
\end{equation}
converts problem \eqref{IVPA} into the autonomous one
\begin{equation}\label{IVPauto}
	\left\lbrace
	\begin{array}{rcl}
		&&w''= \left(\dfrac{n-2k}{k}\right)\left(w'+2k+\sigma\right)^{1-k}\\[0.5em]
		&& \qquad \times\left((2k+\sigma)^k e^{-w}-(w'+2k+\sigma)^k\right),\\[0.5em]
		&&\lim\limits_{t\to -\infty}\left(w(t)+(2k+\sigma)t\right) = 0.
	\end{array}
	\right.
\end{equation}

Conversely, the following lemma holds.
\begin{lemma}\label{local}
There is a unique solution $w=w(t)$ of problem \eqref{IVPauto} in $(-\infty,-T_1]$, for $T_1$ sufficiently large.
\end{lemma}
\begin{proof}

Introducing $v=v(t)$ by
\begin{equation*}
v(t):=w(t)+(2k+\sigma)t,
\end{equation*}
we shall solve
\begin{equation}\label{IVPv}
	\left\lbrace \begin{array}{rcl}
		(e^{(n-2k)t}(v')^k)'&=&\left(2k+\sigma\right)^k(n-2k)e^{-v(t)+(n+\sigma)t},\\[0.5em]
		\lim\limits_{t\to -\infty} v(t)&=&0.
	\end{array}\right.
\end{equation}

Problem \eqref{IVPv} is transformed into an equivalent integral equation
\begin{equation}\label{fixedpoint}
v(t)=C\int_{-\infty}^{t}\left(e^{-(n-2k)\eta}\int_{-\infty}^{\eta} e^{-v(\xi)+(n+\sigma)\xi}\,d\xi\right)^{\frac{1}{k}}d\eta:=\Phi_k(v)(t),
\end{equation}
where
\begin{equation*}
C=\left((2k+\sigma)^k(n-2k)\right)^\frac{1}{k}.
\end{equation*}

To prove the existence of a unique solution of \eqref{fixedpoint}, we take the Banach space\\
$\mathscr{X}=\{v=v(t): v\in C((-\infty,-T_1]) \text{ and}\, \lim\limits_{t\to -\infty}v(t)=0\}$ equipped with the supremum norm $\norm{\cdot}$, where the positive constant $T_1$ is chosen later. We show the existence of a fixed point of $\Phi_k$ in $\mathscr{X}$ by the Banach contraction principle.

In fact, for functions $v_i\; (i=1,2)$ in the ball $\mathscr{B}:=\{v\in\mathscr{X}: \norm{v}\leq 1\}$, we have the estimate
\begin{equation}\label{ineqone}
\norm{\Phi_k(v_1)-\Phi_k(v_2)}\leq C\int_{-\infty}^{t}\left\arrowvert h_1(v_1,\eta)^{\frac{1}{k}}-h_2(v_2,\eta)^{\frac{1}{k}}\right\arrowvert d\eta,
\end{equation}
where
$
h_i(v_i,\eta)=e^{-(n-2k)\eta}\int_{-\infty}^\eta e^{-v_i(\xi)+(n+\sigma)\xi} d\xi\,\, \text{ for}\; i=1,2.
$

Since \(-1\leq v_1,v_2\leq 1\), it is easy to see that
\begin{equation*}
h_i(v_i,\eta) \geq\frac{e^{(2k+\sigma)\eta}}{(n+\sigma)e} \,\, \text{ for}\; i=1,2.
\end{equation*}

On the other hand, from the elementary inequality
\begin{equation*}
\abs{a^{\frac{1}{k}} - b^{\frac{1}{k}}} \leq\left(\frac{2}{a^{\frac{k-1}{k}} + b^{\frac{k-1}{k}}}\right)\abs{a-b},\,\forall a,b>0,
\end{equation*}
we deduce that
\begin{equation*}
\abs{h_1(v_1,\eta)^{\frac{1}{k}} - h_2(v_2,\eta)^{\frac{1}{k}}} \leq \left((n+\sigma)e\right)^{\frac{k-1}{k}} e^{-\frac{(k-1)(2k+\sigma)}{k}\eta} \abs{h_1(v_1,\eta)-h_2(v_2,\eta)}.
\end{equation*}

Thus, from \eqref{ineqone} we have the estimates
\begin{equation*}
\begin{split}
\norm{\Phi_k(v_1)-\Phi_k(v_2)}&\leq C'\!\!\int_{-\infty}^{t}\!\!\!\! e^{-\frac{(k-1)\sigma+(n-2)k}{k}\,\eta}\left(\int_{-\infty}^{\eta}\!\!\!\! e^{(n+\sigma)\xi}\abs{e^{-v_1(\xi)}- e^{-v_2(\xi)}} d\xi\right) d\eta\\
&\leq C'e\int_{-\infty}^{t}\!\!\! e^{-\frac{(k-1)\sigma+(n-2)k}{k}\,\eta}\left(\int_{-\infty}^{\eta}\!\!\! e^{(n+\sigma)\xi}\abs{v_1(\xi)- v_2(\xi)} d\xi\right) d\eta\\
&\leq \frac{C'e}{n+\sigma}\left(\int_{-\infty}^{t}\!\!\! e^{\frac{2k+\sigma}{k}\eta}d\eta\right)\norm{v_1- v_2}\\
&\leq \frac{kC'e}{(n+\sigma)(2k+\sigma)}e^{-\left(\frac{2k+\sigma}{k}\right)T_1}\norm{v_1- v_2}\\
\end{split}
\end{equation*}
and
\begin{equation*}
\norm{\Phi_k(v_1)}\leq\frac{kC'e}{(n+\sigma)(2k+\sigma)}e^{-\left(\frac{2k+\sigma}{k}\right)T_1}
\end{equation*}
where
\begin{equation*}
C'=C\left((n+\sigma)e\right)^{\frac{k-1}{k}}
\end{equation*}

Consequently, $\Phi_k$ has a unique fixed point $v=v(t)\in\mathscr{B}\subset\mathscr{X},$ provided that $T_1$ is sufficiently large.
\end{proof}

\begin{proof}[Proof of Theorem \ref{thm:solext}]
With the solution obtained in Lemma \ref{local}, $w=w(t)=v(t)-(2k+\sigma)t$, we define the orbit
\begin{equation*}
\mathcal{O}=\{(w,z): (w,z)=(w(t),z(t))\}.
\end{equation*}
	
Here $z(t)=\frac{dw}{dt}(t)$.
This orbit is generated by the autonomous system
\begin{equation}\label{autosystem}
	\left\lbrace \begin{array}{rcl}
		\frac{dw}{dt}&=&z,\\[0.5em]
		\frac{dz}{dt}&=&\left(\frac{n-2k}{k}\right)(z+2k+\sigma)^{1-k}
		\left((2k+\sigma)^k e^{-w} - (z+2k+\sigma)^k\right),
	\end{array}\right.
\end{equation}
together with the limit condition in \eqref{IVPauto}.
	
Notice that $u'(r)>0$ for all $r\in(0,1)$ and \eqref{Emdentrans} ensures that the orbit
$\mathcal{O}$ is asymptotic to the line $z=-2k-\sigma$ as $t\to -\infty$ in the $(w,z)$
phase plane.
	
By Lemma \ref{local} we have local existence of the orbit near $t=-\infty$.
Global existence follows from the fact that system \eqref{autosystem} is Lipschitz
continuous away from the line $z=-2k-\sigma$. To see this, let $X=(w,z)$ and define
\begin{equation*}
	F(X)
	=
	\left(
	z,
	\left(\frac{n-2k}{k}\right)(z+2k+\sigma)^{1-k}
	\left((2k+\sigma)^k e^{-w}-(z+2k+\sigma)^k\right)
	\right).
\end{equation*}

Set
\begin{equation*}
	a=\frac{n-2k}{k},
	\;
	b=2k+\sigma,
\end{equation*}
and define
\begin{equation*}
	H(w,z)=b^k(z+b)^{1-k}e^{-w}-z-b.
\end{equation*}

Thus,
\begin{equation*}
	F(w,z)=\left(z,a\,H(w,z)\right).
\end{equation*}

Let $X_1=(w_1,z_1)$ and $X_2=(w_2,z_2)$. Then
\begin{equation*}
	\begin{split}
		\abs{F(X_2)-F(X_1)}^2
		&=
		(z_2-z_1)^2+a^2\abs{H(X_2)-H(X_1)}^2.
	\end{split}
\end{equation*}

By the mean value theorem, there exists $t_0\in(0,1)$ such that
\begin{equation*}
	H(X_2)-H(X_1)
	=
	\nabla H(X_1+t_0(X_2-X_1))\cdot (X_2-X_1).
\end{equation*}

Applying the Cauchy--Schwarz inequality, we obtain
\begin{equation*}
	\abs{H(X_2)-H(X_1)}
	\le
	\abs{\nabla H(X_1+t_0(X_2-X_1))}\,\abs{X_2-X_1},
\end{equation*}
and, since $(z_2-z_1)^2\le\abs{X_2-X_1}^2$, it follows that
\begin{equation*}
	\abs{F(X_2)-F(X_1)}
	\le
	\sqrt{1+a^2\abs{\nabla H(X_1+t_0(X_2-X_1))}^2}\,\abs{X_2-X_1}.
\end{equation*}

From
\begin{equation*}
	\nabla H(X)
	=
	\left(
	-b^k(z+b)^{1-k}e^{-w},
	b^k(1-k)(z+b)^{-k}e^{-w}-1
	\right),
\end{equation*}
we see that $\nabla H$ is continuous on every compact subset of $\{z>-b\}$. Hence, defining
\begin{equation*}
	L=\max_{t\in[0,1]}\sqrt{1+a^2\abs{\nabla H\left(X_1+t(X_2-X_1)\right)}^2},
\end{equation*}
we have $L<\infty$ and
\begin{equation*}
	\abs{F(X_2)-F(X_1)}\le L\,\abs{X_2-X_1}.
\end{equation*}

Consequently, $F$ is locally Lipschitz in the region $\{z>-2k-\sigma\}$.
		
On the other hand, the only stationary point of \eqref{autosystem} is $(0,0)$. We exclude the possibility of a limit cycle by the Bendixson-Dulac theorem.
	
Define
\begin{equation*}
D(w,z)=(z+2k+\sigma)^{k-1}.
\end{equation*}
	
On the domain $\mathfrak{D}=\{(w,z)\in\mathbb{R}^{2}: z>-2k-\sigma\}$ one computes
\begin{equation*}
\frac{\partial}{\partial w}\left(D\,\frac{dw}{dt}\right)
+
\frac{\partial}{\partial z}\left(D\,\frac{dz}{dt}\right)
= -(n-2k)D(w,z)<0,
\end{equation*}
which shows that no periodic orbit exists in $\mathfrak{D}$.
	
The eigenvalues of the linearization at $(0,0)$ are
\begin{equation*}
\frac{1}{2}\left(
-(n-2k) \pm
\sqrt{(n-2k)\left(n-2k-\frac{8k+4\sigma}{k}\right)}
\right).
\end{equation*}
	
Thus, $(0,0)$ is a stable spiral precisely when
\begin{equation*}
2k<n<2k+8+\frac{4\sigma}{k}.
\end{equation*}
	
From \eqref{IVPauto} we obtain
\begin{equation}\label{ODE}
\frac{dz}{dw}
= \frac{n-2k}{k\,z\,(z+2k+\sigma)^{k-1}}
\left((g(w)+2k+\sigma)^{k} - (z+2k+\sigma)^{k}\right).
\end{equation}
	
The curve
\begin{equation*}
z=g(w)=(2k+\sigma)\left(e^{-\frac{w}{k}}-1\right)
\end{equation*}
passes through the point $(0,0)$ and splits the half-plane $\{z>-2k-\sigma\}$ into four
regions:
\begin{align*}
\mathcal{C}_{1}&=\{(w,z): z+2k+\sigma>0,\, z<0,\, z<g(w)\},\\
\mathcal{C}_{2}&=\{(w,z): z+2k+\sigma>0,\, z>0,\, z<g(w)\},\\
\mathcal{C}_{3}&=\{(w,z): z+2k+\sigma>0,\, z>0,\, z>g(w)\},\\
\mathcal{C}_{4}&=\{(w,z): z+2k+\sigma>0,\, z<0,\, z>g(w)\}.
\end{align*}
	
Since $u'(r)>0$ for every $r>0$, the orbit lies in the half-plane
\begin{equation*}
\{(w,z): z>-2k-\sigma\}.
\end{equation*}
	
Next, we determine the region where the orbit begins. For this,
consider the limit
\begin{equation*}
\lim_{t\to -\infty}
r^{-\frac{2k+\sigma}{k}}\left(g(w(t))-z(t)\right).
\end{equation*}
	
Since $r=r(t)\to0^{+}$ when $t\to -\infty$, we may rewrite this limit as
\begin{align*}
&\lim_{r\to 0^{+}}
r^{-\frac{2k+\sigma}{k}}
\Biggl(
\left(
\frac{(2k+\sigma)^{k}\lambda}
{\tilde{\lambda}(k)}
\right)^{\frac{1}{k}}
r^{\frac{2k+\sigma}{k}}
e^{-\frac{u(r)}{k}}
- r\,u'(r)
\Biggr)  \\
&\; =
\lim_{r\to 0^{+}}
\Biggl(
\left(
\frac{(2k+\sigma)^{k}\lambda}
{\tilde{\lambda}(k)}
\right)^{\frac{1}{k}}
e^{-\frac{u(r)}{k}}
- r^{-\frac{\sigma}{k}}
\frac{u'(r)}{r}
\Biggr).
\end{align*}
	
From \eqref{IVPA} and L'H\^{o}pital's rule, the limit above is equal to
\begin{equation*}
\left(
\frac{(2k+\sigma)^{k}\lambda e^{-A}}{\tilde{\lambda}(k)}
\right)^{\frac{1}{k}}
-
\left(
\frac{\lambda e^{-A}}{(n+\sigma)c_{n,k}}
\right)^{\frac{1}{k}}.
\end{equation*}
	
Factoring out the common term yields
\begin{equation*}
\left(\frac{\lambda e^{-A}}{c_{n,k}}\right)^{\frac{1}{k}}
\left(
\left(\frac{1}{n-2k}\right)^{\frac{1}{k}}
-
\left(\frac{1}{n+\sigma}\right)^{\frac{1}{k}}
\right) > 0.
\end{equation*}
	
Thus, the orbit necessarily starts in the region $\mathcal{C}_{1}$. Since $-2k-\sigma<z<0$ in $\mathcal{C}_{1}$, Equation \eqref{ODE} implies that the orbit cannot escape to $w=-\infty$. Moreover, \eqref{ODE} shows that the motion in $\mathcal{C}_{1}$ is leftward and upward. Therefore, either the orbit remains forever inside $\mathcal{C}_{1}$, or it exits it at some time $t_{1}$. If it remained in $\mathcal{C}_{1}$ for all $t$, then $(w(t),z(t))$ would converge to the stationary point $(0,0)$ as $t\to+\infty$, which is impossible because $(0,0)$ is a spiral attractor. Hence the orbit exits $\mathcal{C}_{1}$ at a point where $z(t_{1})=0$ and
\begin{equation*}
g(w(t_{1})) = (2k+\sigma)\left(e^{-\frac{w(t_{1})}{k}}-1\right) \ge 0.
\end{equation*}
In fact, $g(w(t_{1}))>0$, since $g(w)=0$ only when $w=0$, and reaching $w=0$ would force the orbit to reach $(0,0)$ in finite time, which is impossible.
Thus, the orbit enters $\mathcal{C}_{2}$ at time $t_{1}$.
A similar argument shows that it successively enters $\mathcal{C}_{3}$, $\mathcal{C}_{4}$,
$\mathcal{C}_{1}$, and so on, remaining in a bounded region of the phase plane.
Hence it must converge to the unique stationary point $(0,0)$.
	
By \eqref{Emdentrans}, the boundary condition $u(1)=0$ is equivalent to
\begin{equation*}
w(\tau)+(2k+\sigma)\tau+A=0,
\end{equation*}
where $\tau$ satisfies
\begin{equation*}
\left(\frac{\tilde{\lambda}(k)}{\lambda e^{-A}}\right)^{\frac{1}{2k+\sigma}} e^{\tau}=1.
\end{equation*}
	
This condition is equivalent to
\begin{equation*}
w(\tau) = -\log\left(\frac{\lambda}{\tilde{\lambda}(k)}\right).
\end{equation*}
	
From the phase plane analysis, we obtain infinitely many values of $\tau$ when
$\lambda=\tilde{\lambda}(k)$ and arbitrarily many when $\lambda$ is sufficiently close to
$\tilde{\lambda}(k)$.
This proves statement $i)$.
	
The singular solution $\tilde{u}$ defined in \eqref{singularsol}
corresponds to the stationary point $(0,0)$ of \eqref{autosystem}.
When $n\ge 2k+8+\frac{4\sigma}{k}$, this stationary point is a stable node, and the proof of
statement $ii)$ follows by standard arguments, which we omit.
\end{proof}
The following result explains why the condition $\sigma>-2k$ is needed.
\begin{lemma}\label{lem:nonexist}
For $\sigma \leq -2k$, problem~\eqref{eq:main} admits no solution in $\Phi^{k,\sigma}(B)$, whether radial or non-radial.
\end{lemma}

\begin{proof}
We argue by contradiction. Assume that $u \in \Phi^{k,\sigma}(B)$ is a solution of~\eqref{eq:main}.
Define the radial function $v = v(\abs{x})$ as the spherical average of $u$:
\begin{equation*}
v(r) := \dashint_{\partial B_r} u \, dS, \; 0<r<1,
\end{equation*}
where $B_r \subset B$ denotes the open ball of radius $r$ centered at the origin.	
From inequality \eqref{Eq:Nineq} restricted to functions $u$ defined on the sphere $\partial B_r$ with $0<r<1$, we see that the classical inequality
\begin{equation*}
	\Delta u\geq c_{n,1,k} S_{k}\left(D^{2}u\right)^{\frac{1}{k}}
\end{equation*}
also holds.
 Thus, using this inequality and the fact that $u$ solves~\eqref{eq:main}, that is, $S_{k}\left(D^{2}u\right) = \lambda \abs{x}^{\sigma} e^{-u}$, and applying Jensen’s inequality to the convex function $t \mapsto e^{-\frac{t}{k}}$, we obtain for $0<r<1$
\begin{equation}\label{eq:Macjen}
	\Delta v(r)
	= \dashint_{\partial B_r} \Delta u \, dS
	\geq c_{n,1,k} \lambda^{\frac{1}{k}} r^{\frac{\sigma}{k}}
	\dashint_{\partial B_r} e^{-\frac{u}{k}} \, dS
	\geq C_{1}(n,k,\lambda)\,r^{\frac{\sigma}{k}} e^{-\frac{v(r)}{k}}.
\end{equation}
	
Integrating over the ball $B_r$ with $0<r<1$ and invoking Green’s theorem yields
\begin{equation*}
nr^{\,n-1} \omega_n \, v'(r)
= \int_{\partial B_r} \frac{\partial v}{\partial \nu} \, dS
= \int_{B_r} \Delta v \, dx
\geq C_{1}(n,k,\lambda)\int_{B_r} \abs{x}^{\frac{\sigma}{k}} e^{-\frac{v}{k}} \, dx,
\end{equation*}
hence $v'(r) > 0$ for all $r \in (0,1)$. Moreover, since $\abs{x}^{\sigma} e^{-u} \in L^{1}(B)$,
we necessarily have $\sigma > -n$.
	
Now integrate inequality~\eqref{eq:Macjen} over $(r_{1},r)$ with $0 < r_{1} < r < 1$:
\begin{equation*}
r^{\,n-1} v'(r)
\geq r_{1}^{\,n-1} v'(r_{1})
+ {C_{2}}(n,k,\lambda)\int_{r_{1}}^{r} s^{\,n-1+\frac{\sigma}{k}} e^{-\frac{v(s)}{k}} \, ds.
\end{equation*}
	
Because $\abs{x}^{\frac{\sigma}{k}} e^{-\frac{v}{k}} \in L^{1}(B)$ and $v' >0$, letting $r_{1} \to 0$ gives for $0<r<1$
\begin{equation*}
r^{\,n-1} v'(r)
\geq {C_{2}}(n,k,\lambda)\int_{0}^{r} s^{\,n-1+\frac{\sigma}{k}} e^{-\frac{v(s)}{k}} \, ds.
\end{equation*}
	
Since $n + \frac{\sigma}{k} > 0$ (a consequence of $\sigma > -n$ and $k \geq 1$) and $v$ is strictly increasing, we may bound the integrand from below to obtain
\begin{equation*}
r^{\,n-1} v'(r)
\geq {C_{3}}(n,k,\lambda)\,r^{\,n+\frac{\sigma}{k}} e^{-\frac{v(r)}{k}}.
\end{equation*}
	
Rearranging yields, for any $0 < r_{1} < r < 1$,
\begin{equation*}
e^{\frac{v(r)}{k}}
\geq {C_{4}}(n,k,\lambda)\int_{r_{1}}^{r} s^{\,1 + \frac{\sigma}{k}} \, ds.
\end{equation*}
	
However, the assumption $\sigma \leq -2k$ implies $1 + \frac{\sigma}{k} \leq -1$, so the integral
$\int_{r_{1}}^{r} s^{\,1 + \frac{\sigma}{k}} \, ds$ diverges as $r_{1} \to 0^{+}$.
This contradicts the finiteness of $v(r)$ for $0<r<1$, and hence no such solution $u$ can exist.
\end{proof}

The following result establishes that inequality \eqref{weightineq}, together with the nonnegativity of $S_k$, forces the solution $u$ to satisfy $\Lambda\left(D^2 u(x)\right) \in \overline{\Gamma_k}$, that is, $S_j\left(D^2 u(x)\right)\geq 0$ for every $j = 1,\dots, k$.
\begin{lemma}[Weighted condition implies membership in $\overline{\Gamma_k}$]
	\label{lem:peso_implica_Gammak}
	Let $\Omega \subset \mathbb{R}^n$ be an open set with $0 \in \Omega$, and let
	$u \in C^2(\Omega \setminus \{0\})$. Assume that, for every $x \in \Omega\setminus\{0\}$,
	\begin{equation*}
		\abs{x}^{2k} S_k\left(D^2 u(x)\right) \ge 0,
	\end{equation*}
	and, for $j=1,\ldots,k$, the analogue of the weighted inequality \eqref{weightineq} holds in $\Omega$; that is,
	\begin{equation*}
		\abs{x}^{2j}
		\left(
		S_j\left(D^2 u(x)\right)
		-
		c_{n,j,k} S_k\left(D^2 u(x)\right)^{\frac{j}{k}}
		\right)
		\ge 0,
		\;\text{for all }x\in\Omega,
	\end{equation*}
	where
	\begin{equation*}
	c_{n,j,k} = \frac{c_{n,j}}{c_{n,k}^{\frac{j}{k}}},
	\end{equation*}
	and
	\begin{equation*}
		c_{n,j}=
		\begin{cases}
			\dfrac{\binom{n}{j}}{n} & \text{in the radial setting},\\[0.5em]
			\binom{n}{j} & \text{in the general case}.
		\end{cases}
	\end{equation*}
	
	Then
	\begin{equation*}
		\Lambda\left(D^2 u(x)\right) \in \overline{\Gamma_k}
		:=
		\left\{
		\Lambda \in \mathbb{R}^n :
		\gamma_j(\Lambda) \ge 0,\ j=1,\ldots,k
		\right\},
	\end{equation*}
	for all $x \in \Omega \setminus \{0\}$.
\end{lemma}

\begin{proof}
	Fix $x\in\Omega\setminus\{0\}$. Since $\abs{x}^{2k}S_k\left(D^2 u(x)\right)\ge 0$, it follows that
	\begin{equation*}
	S_k\left(D^2 u(x)\right)\ge 0.
	\end{equation*}
	
	Hence, the quantity $S_k\left(D^2 u(x)\right)^{\frac{j}{k}}$ is well defined for every $j=1,\dots,k$.
	
	Moreover, since $\abs{x}^{2j}>0$ and $c_{n,j,k}>0$ for each $j$, the weighted inequality implies
	\begin{equation*}
	S_j\left(D^2 u(x)\right)
	\ge
	c_{n,j,k}\,S_k\left(D^2 u(x)\right)^{\frac{j}{k}},
	\;\text{for }j=1,\ldots,k.
	\end{equation*}
	
	This yields $S_j\left(D^2 u(x)\right)\ge 0$ for every $j=1,\dots,k$, and therefore
	\begin{equation*}
	\Lambda\left(D^2 u(x)\right)\in\overline{\Gamma_k}.
	\end{equation*}
	
	Since $x\in\Omega\setminus\{0\}$ was arbitrary, the conclusion follows.
\end{proof}

\begin{remark}
	Assume, in addition to the weighted condition in Lemma~\ref{lem:peso_implica_Gammak}, that there exists a constant $\tau>0$ such that
	\begin{equation*}
	S_k\left(D^2 u(x)\right)\ge \tau \abs{x}^{-2k}>0,
	\end{equation*}
	for all $x\in\Omega\setminus\{0\}$. Then, from
	\begin{equation*}
	\abs{x}^{2j}
	\left(
	S_j\left(D^2 u(x)\right)
	- c_{n,j,k}S_k\left(D^2 u(x)\right)^{\frac{j}{k}}
	\right)
	\ge 0,
	\end{equation*}
	we obtain
	\begin{equation*}
	S_j\left(D^2 u(x)\right)
	\ge c_{n,j,k} S_k\left(D^2 u(x)\right)^{\frac{j}{k}}
	\ge c_{n,j,k}\tau^{\frac{j}{k}} \abs{x}^{-2j}>0,
	\end{equation*}
	for every $j=1,\dots,k$ and every $x\in\Omega\setminus\{0\}$. Consequently,
	\begin{equation*}
	\Lambda\left(D^2 u(x)\right)\in\Gamma_k,
	\end{equation*}
	for all $x\in\Omega\setminus\{0\}$. Thus, the eigenvalue vector belongs to the open cone $\Gamma_k$.
\end{remark}

We now give a proof of the comparison principle for the $k$-Hessian. Although this result is well known, we include the proof for completeness. We point out that the notion of $k$-convexity is used on the punctured domain in order to take into account the singularity at $x=0$; see statement $i)$ below.

\begin{lemma}[Comparison principle for the $k$-Hessian with an isolated singularity]
	\label{lem:weak_comp_Sk}
	Let $\Omega\subset\mathbb{R}^n$ be a bounded domain with $0\in\Omega$.
	Let
	\begin{equation*}
		u,v\in C^2(\Omega\setminus\{0\})\cap C(\overline{\Omega}).
	\end{equation*}
	Assume
	
	\begin{enumerate}[label=\roman*)]
		
		\item \label{hyp:k-admissible}
		$u$ and $v$ are $k$-admissible in $\Omega\setminus\{0\}$, i.e.,
		\begin{equation*}
			\Lambda\left(D^2 u(x)\right),
			\Lambda\left(D^2 v(x)\right)\in\Gamma_k
			\;\,\text{for all }x\in\Omega\setminus\{0\}.
		\end{equation*}
		Equivalently,
		\begin{equation*}
			S_j\left(D^2u(x)\right)>0,
			\;
			S_j\left(D^2v(x)\right)>0,
			\; j=1,\ldots,k,
		\end{equation*}
		for all $x\in\Omega\setminus\{0\}$.
		
		\item \label{hyp:ineq-Sk}
		\begin{equation*}
			S_k\left(D^2 u(x)\right)\ge S_k\left(D^2 v(x)\right)
			\;\text{for all }x\in\Omega\setminus\{0\}.
		\end{equation*}
		
		\item \label{hyp:boundary}
		\begin{equation*}
			u\le v \;\text{on }\partial\Omega.
		\end{equation*}
		
		\item \label{hyp:singular-point}
		\begin{equation*}
			u(0)\le v(0).
		\end{equation*}
		
	\end{enumerate}
	
	Then
	\begin{equation*}
		u\le v \;\text{in }\overline{\Omega}.
	\end{equation*}
\end{lemma}

\begin{proof}
	We argue by contradiction. Suppose that
	\begin{equation*}
		M := \max_{\overline{\Omega}}(u-v) > 0.
	\end{equation*}
	Set $w:=u-v$.
	
	By hypotheses \textit{\ref{hyp:boundary}} and \textit{\ref{hyp:singular-point}},
	the positive maximum of $w$ cannot be attained on $\partial\Omega$ nor at the
	isolated point $0$. Hence there exists
	\begin{equation*}
		x_0\in\Omega\setminus\{0\}
	\end{equation*}
	such that
	\begin{equation*}
		w(x_0)=M>0.
	\end{equation*}
	
	Choose $r>0$ such that
	\begin{equation*}
		\overline{B_r(x_0)}\subset \Omega\setminus\{0\}.
	\end{equation*}

\smallskip	 \noindent\textbf{Step 1. Linearization via the integral formula.}
	By the fundamental theorem of calculus,
	\begin{equation}\label{eq:int-linearization}
		\begin{split}
			S_k\left(D^2 u\right) - S_k\left(D^2 v\right)
			&= \int_0^1 \frac{d}{dt}S_k\left(D^2(v+tw)\right)\,dt\\
			&= \int_0^1 S_k^{ij}\left(D^2(v+tw)\right)D_{ij}w\,dt.
		\end{split}
	\end{equation}
	Here
	\begin{equation*}
		S_k^{ij}(A):=\frac{\partial S_k}{\partial a_{ij}}(A)
	\end{equation*}
	denotes the Newton tensor associated with $S_k$.
	
	Define
	\begin{equation}\label{eq:coefficients}
		a_{ij}(x) :=
		\int_0^1 S_k^{ij}\left(D^2(v(x)+tw(x))\right)\,dt,
		\; x\in B_r(x_0).
	\end{equation}
	
	Then \eqref{eq:int-linearization} yields
	\begin{equation}\label{eq:elliptic-ineq}
		\sum_{i,j=1}^n a_{ij}(x)D_{ij}w(x)
		=
		S_k\left(D^2 u(x)\right)-S_k\left(D^2 v(x)\right)
		\ge 0
	\end{equation}
	for all $x\in B_r(x_0)$, by hypothesis \textit{\ref{hyp:ineq-Sk}}.

\smallskip \noindent	\textbf{Step 2. Uniform ellipticity.}
	For each $t\in[0,1]$, the matrix
	\begin{equation*}
		D^2(v+tw)=(1-t)D^2v+tD^2u
	\end{equation*}
	lies on the segment joining $D^2v$ and $D^2u$.
	Since both $u$ and $v$ are $k$-admissible by
	\textit{\ref{hyp:k-admissible}} and $\Gamma_k$ is convex, it follows that
	\begin{equation*}
		\Lambda\left(D^2(v+tw)(x)\right)\in\Gamma_k
	\end{equation*}
	for every $x\in B_r(x_0)$ and every $t\in[0,1]$.
	
	For matrices whose eigenvalues belong to $\Gamma_k$, the Newton tensor
	\[
	\left(S_k^{ij}(A)\right)_{i,j=1}^n
	\]
	is positive definite; see \cite{CaNS85,TrWa97}.
	By compactness of
	\[
	\overline{B_r(x_0)}\times[0,1],
	\]
	the averaged coefficient matrix $(a_{ij}(x))$ is uniformly elliptic in
	$B_r(x_0)$. Hence there exists $\lambda_0>0$ such that
	\begin{equation}\label{eq:uniform-ellipticity}
		\sum_{i,j=1}^n a_{ij}(x)\xi_i\xi_j
		\ge \lambda_0|\xi|^2,
		\;
		\forall \xi\in\mathbb{R}^n,\;
		\forall x\in\overline{B_r(x_0)}.
	\end{equation}
	
\smallskip \noindent	\textbf{Step 3. Application of the strong maximum principle.}
	Define the second-order linear operator
	\begin{equation*}
		Lw:=\sum_{i,j=1}^n a_{ij}(x)D_{ij}w.
	\end{equation*}
	
	From \eqref{eq:elliptic-ineq} and \eqref{eq:uniform-ellipticity}, we have
	\begin{equation*}
		Lw\ge 0
		\;\text{in }B_r(x_0).
	\end{equation*}
	Moreover,
	\begin{equation*}
		w(x_0)=M=\max_{\overline{\Omega}}w.
	\end{equation*}
	
	Thus, $w$ attains a positive interior maximum in $B_r(x_0)$.
	By the strong maximum principle for linear uniformly elliptic operators (see \cite[Theorem 3.5]{GilbargTrudinger2001}), $w$ is constant in
	$B_r(x_0)$, and hence, by connectedness, in the connected component of
	$\Omega\setminus\{0\}$ containing $x_0$.
	
	This contradicts the fact that $w\le 0$ on $\partial\Omega$.
	Therefore,
	\begin{equation*}
		\max_{\overline{\Omega}}(u-v)\le 0,
	\end{equation*}
	and consequently
	\begin{equation*}
		u\le v \;\text{in }\overline{\Omega}.\qedhere
	\end{equation*}
\end{proof}

\bigskip

\bibliographystyle{plain}
\bibliography{kHessianbib}

@book {AmPr93,
    AUTHOR = {Ambrosetti, A. and Prodi, G.},
     TITLE = {A primer of nonlinear analysis},
    SERIES = {Cambridge Studies in Advanced Mathematics},
    VOLUME = {34},
 PUBLISHER = {Cambridge University Press, Cambridge},
      YEAR = {1993},
     PAGES = {viii+171},
      ISBN = {0-521-37390-5},
   MRCLASS = {58C15 (35J60 46N20 47H15 47N20 58E07)},
  MRNUMBER = {1225101},
MRREVIEWER = {Jean Mawhin},
}

@Article{CaCS09,
  Title                    = {{Regularity of radial minimizers of reaction equations involving the {$p$}-{L}aplacian}},
  Author                   = {Cabr{\'e}, X. and Capella, A. and Sanch{\'o}n, M.},
  Journal                  = {Calc. Var. Partial Differential Equations},
  Year                     = {2009},
  Number                   = {4},
  Pages                    = {475--494},
  Volume                   = {34},

  Doi                      = {10.1007/s00526-008-0192-3},
  Fjournal                 = {Calculus of Variations and Partial Differential Equations},
  ISSN                     = {0944-2669},
  Mrclass                  = {35J60 (35B35 35D10)},
  Mrnumber                 = {2476421 (2009k:35064)},
  Mrreviewer               = {Eugen Viszus},
  Url                      = {http://dx.doi.org/10.1007/s00526-008-0192-3}
}

@article {CaNS85,
    AUTHOR = {L. Caffarelli and L. Nirenberg and J. Spruck},
     TITLE = {The {D}irichlet problem for nonlinear second-order elliptic
              equations. {III}. {F}unctions of the eigenvalues of the
              {H}essian},
   JOURNAL = {Acta Math.},
  FJOURNAL = {Acta Mathematica},
    VOLUME = {155},
      YEAR = {1985},
    NUMBER = {3-4},
     PAGES = {261--301},
      ISSN = {0001-5962},
     CODEN = {ACMAA8},
   MRCLASS = {35J65 (53C40 58G30)},
  MRNUMBER = {806416 (87f:35098)},
MRREVIEWER = {Philippe Delano{\"e}},
       DOI = {10.1007/BF02392544},
       URL = {http://dx.doi.org/10.1007/BF02392544},
}

@article {Cabre17,
    AUTHOR = {Cabr\'e, X.},
     TITLE = {Boundedness of stable solutions to semilinear elliptic
              equations: a survey},
   JOURNAL = {Adv. Nonlinear Stud.},
  FJOURNAL = {Advanced Nonlinear Studies},
    VOLUME = {17},
      YEAR = {2017},
    NUMBER = {2},
     PAGES = {355--368},
      ISSN = {1536-1365},
   MRCLASS = {35J91 (35-06 35B65)},
  MRNUMBER = {3641647},
       DOI = {10.1515/ans-2017-0008},
       URL = {http://dx.doi.org/10.1515/ans-2017-0008},
}

@book {Dupaigne11,
    AUTHOR = {Dupaigne, L.},
     TITLE = {Stable solutions of elliptic partial differential equations},
    SERIES = {Chapman \& Hall/CRC Monographs and Surveys in Pure and Applied
              Mathematics},
    VOLUME = {143},
 PUBLISHER = {Chapman \& Hall/CRC, Boca Raton, FL},
      YEAR = {2011},
     PAGES = {xiv+321},
      ISBN = {978-1-4200-6654-8},
   MRCLASS = {35-02 (35B08 35B32 35B35 35J91 35J92)},
  MRNUMBER = {2779463},
MRREVIEWER = {Jos\~A\copyright{} C. Sabina de Lis},
       DOI = {10.1201/b10802},
       URL = {http://dx.doi.org/10.1201/b10802},
}

@article {Gelfand63,
    AUTHOR = {Gelfand, I.M.},
     TITLE = {Some problems in the theory of quasilinear equations},
   JOURNAL = {Amer. Math. Soc. Transl. (2)},
  FJOURNAL = {American Mathematical Society Translations},
    VOLUME = {29},
      YEAR = {1963},
     PAGES = {295--381},
      ISSN = {0065-9290},
   MRCLASS = {35.00},
  MRNUMBER = {0153960 (27 \#3921)},
}

@Article{GhMo11,
  Title                    = {{Bessel pairs and optimal {H}ardy and {H}ardy-{R}ellich inequalities}},
  Author                   = {Ghoussoub, N. and Moradifam, A.},
  Journal                  = {Math. Ann.},
  Year                     = {2011},
  Number                   = {1},
  Pages                    = {1--57},
  Volume                   = {349},

  Coden                    = {MAANA},
  Doi                      = {10.1007/s00208-010-0510-x},
  Fjournal                 = {Mathematische Annalen},
  ISSN                     = {0025-5831},
  Mrclass                  = {35A23 (31B15 42B20)},
  Mrnumber                 = {2753796},
  Mrreviewer               = {B. S. Rubin},
  Url                      = {http://dx.doi.org/10.1007/s00208-010-0510-x}
}

@book{GilbargTrudinger2001,
author    = {Gilbarg, D. and Trudinger, N.S.},
title     = {Elliptic Partial Differential Equations of Second Order},
publisher = {Springer-Verlag},
address   = {Berlin},
edition   = {Reprint of the 1998 edition},
series    = {Classics in Mathematics},
year      = {2001},
doi       = {10.1007/978-3-642-61798-0}
}

@article {JaSc02,
    AUTHOR = {Jacobsen, J. and Schmitt, K.},
     TITLE = {The {L}iouville-{B}ratu-{G}elfand problem for radial
              operators},
   JOURNAL = {J. Differential Equations},
  FJOURNAL = {Journal of Differential Equations},
    VOLUME = {184},
      YEAR = {2002},
    NUMBER = {1},
     PAGES = {283--298},
      ISSN = {0022-0396},
     CODEN = {JDEQAK},
   MRCLASS = {34B15 (35J25 35J60 47J05)},
  MRNUMBER = {1929156 (2003g:34036)},
MRREVIEWER = {Philip Korman},
       DOI = {10.1006/jdeq.2001.4151},
       URL = {http://dx.doi.org/10.1006/jdeq.2001.4151},
}

@article {JoLu73,
    AUTHOR = {Joseph, D.D. and Lundgren, T.S.},
     TITLE = {Quasilinear {D}irichlet problems driven by positive sources},
   JOURNAL = {Arch. Rational Mech. Anal.},
  FJOURNAL = {Archive for Rational Mechanics and Analysis},
    VOLUME = {49},
      YEAR = {1972/73},
     PAGES = {241--269},
      ISSN = {0003-9527},
   MRCLASS = {34B15},
  MRNUMBER = {0340701 (49 \#5452)},
MRREVIEWER = {Jean Mawhin},
}

@article {MiSV19,
    AUTHOR = {Miyamoto, Y. and S\'{a}nchez, J. and Vergara, V.},
     TITLE = {Multiplicity of bounded solutions to the {$k$}-{H}essian
              equation with a {M}atukuma-type source},
   JOURNAL = {Rev. Mat. Iberoam.},
  FJOURNAL = {Revista Matem\'{a}tica Iberoamericana},
    VOLUME = {35},
      YEAR = {2019},
    NUMBER = {5},
     PAGES = {1559--1582},
      ISSN = {0213-2230},
   MRCLASS = {35J60 (35B33 35J25)},
  MRNUMBER = {4018106},
MRREVIEWER = {Florin Catrina},
       DOI = {10.4171/rmi/1092},
       URL = {https://doi.org/10.4171/rmi/1092},
}

@article {Miyamoto15,
    AUTHOR = {Miyamoto, Y.},
     TITLE = {Nonradial maximizers for a {H}\'enon type problem and symmetry
              breaking bifurcations for a {L}iouville-{G}el'fand problem
              with a vanishing coefficient},
   JOURNAL = {Math. Ann.},
  FJOURNAL = {Mathematische Annalen},
    VOLUME = {361},
      YEAR = {2015},
    NUMBER = {3-4},
     PAGES = {787--809},
      ISSN = {0025-5831},
   MRCLASS = {35J20 (35B09 35B32 35J91)},
  MRNUMBER = {3319548},
MRREVIEWER = {Vicen\AA \sterling{}iu D. R\"Adulescu},
       DOI = {10.1007/s00208-014-1089-4},
       URL = {http://dx.doi.org/10.1007/s00208-014-1089-4},
}

@Article{NaSa20, 
 author={Navarro, M.A. and S\'{a}nchez, J.},
 title={Sharp estimates of semistable radial solutions of $k$-{H}essian equations}, 
 journal={Proc. Roy. Soc. Edinburgh Sect. A}, 
 year       = {2020},
 volume     = {150},
 number     = {4},
 pages      = {2083--2115},
 DOI={10.1017/prm.2019.14}
}

@article {NaSa21,
    AUTHOR = {Navarro, M.A. and S\'{a}nchez, J.},
     TITLE = {A characterization of semistable radial solutions of
              {$k$}-{H}essian equations},
   JOURNAL = {J. Math. Anal. Appl.},
  FJOURNAL = {Journal of Mathematical Analysis and Applications},
    VOLUME = {497},
      YEAR = {2021},
    NUMBER = {2},
     PAGES = {124902, 14},
      ISSN = {0022-247X},
   MRCLASS = {35J60},
  MRNUMBER = {4196574},
       DOI = {10.1016/j.jmaa.2020.124902},
       URL = {https://doi.org/10.1016/j.jmaa.2020.124902},
}

@article {NaSu94,
    AUTHOR = {Nagasaki, K. and Suzuki, T.},
     TITLE = {Spectral and related properties about the {E}mden-{F}owler
              equation {$-\Delta u=\lambda e^u$} on circular domains},
   JOURNAL = {Math. Ann.},
  FJOURNAL = {Mathematische Annalen},
    VOLUME = {299},
      YEAR = {1994},
    NUMBER = {1},
     PAGES = {1--15},
      ISSN = {0025-5831},
   MRCLASS = {35P30 (34B15 35B32 35J65)},
  MRNUMBER = {1273074},
MRREVIEWER = {Norbert Weck},
       DOI = {10.1007/BF01459770},
       URL = {http://dx.doi.org/10.1007/BF01459770},
}

@article {OOUb19,
    AUTHOR = {de Oliveira, J.F. and do \'{O}, J.M. and Ubilla,
              P.},
     TITLE = {Existence for a {$k$}-{H}essian equation involving
              supercritical growth},
   JOURNAL = {J. Differential Equations},
  FJOURNAL = {Journal of Differential Equations},
    VOLUME = {267},
      YEAR = {2019},
    NUMBER = {2},
     PAGES = {1001--1024},
      ISSN = {0022-0396},
   MRCLASS = {35J60 (35A15 35J20 35J96)},
  MRNUMBER = {3957979},
MRREVIEWER = {Alan V. Lair},
       DOI = {10.1016/j.jde.2019.01.032},
       URL = {https://doi.org/10.1016/j.jde.2019.01.032},
}

@article {SaVe16,
    AUTHOR = {J. S{\'a}nchez and V. Vergara},
     TITLE = {Bounded solutions of a $k$-{H}essian equation in a ball},
   JOURNAL = {J. Differential Equations},
  FJOURNAL = {Journal of Differential Equations},
    VOLUME = {261},
      YEAR = {2016},
    NUMBER = {1},
     PAGES = {797--820},
     }

@article {TrWa97,
AUTHOR = {Trudinger, N.S. and Wang, X.-J.},
TITLE = {Hessian measures. {I}},
NOTE = {Dedicated to Olga Ladyzhenskaya},
JOURNAL = {Topol. Methods Nonlinear Anal.},
FJOURNAL = {Topological Methods in Nonlinear Analysis},
VOLUME = {10},
YEAR = {1997},
NUMBER = {2},
PAGES = {225--239},
ISSN = {1230-3429},
MRCLASS = {35J60 (28A33 58C20)},
MRNUMBER = {1634570 (2000a:35061)},
MRREVIEWER = {Jean-No{\"e}l Corvellec},
}

@article {WaLe19,
    AUTHOR = {Wang, Y. and Lei, Y.},
     TITLE = {On critical exponents of a {$k$}-{H}essian equation in the
              whole space},
   JOURNAL = {Proc. Roy. Soc. Edinburgh Sect. A},
  FJOURNAL = {Proceedings of the Royal Society of Edinburgh. Section A.
              Mathematics},
    VOLUME = {149},
      YEAR = {2019},
    NUMBER = {6},
     PAGES = {1555--1575},
      ISSN = {0308-2105},
   MRCLASS = {35J60 (35B33 35B51)},
  MRNUMBER = {4034581},
       DOI = {10.1017/prm.2018.58},
       URL = {https://doi.org/10.1017/prm.2018.58},
}

@incollection {Wang09,
    AUTHOR = {Wang, X.-J.},
     TITLE = {The {$k$}-{H}essian equation},
 BOOKTITLE = {Geometric analysis and {PDE}s},
    SERIES = {Lecture Notes in Math.},
    VOLUME = {1977},
     PAGES = {177--252},
 PUBLISHER = {Springer, Dordrecht},
      YEAR = {2009},
   MRCLASS = {35J60 (35B45 35J20 47J30 49N60)},
  MRNUMBER = {2500526 (2010f:35105)},
MRREVIEWER = {Fabiana Leoni},
       DOI = {10.1007/978-3-642-01674-5_5},
       URL = {http://dx.doi.org/10.1007/978-3-642-01674-5_5},
}

@article {Wang94,
    AUTHOR = {Wang, X.- J.},
     TITLE = {A class of fully nonlinear elliptic equations and related
              functionals},
   JOURNAL = {Indiana Univ. Math. J.},
  FJOURNAL = {Indiana University Mathematics Journal},
    VOLUME = {43},
      YEAR = {1994},
    NUMBER = {1},
     PAGES = {25--54},
      ISSN = {0022-2518},
     CODEN = {IUMJAB},
   MRCLASS = {35J65},
  MRNUMBER = {1275451 (95f:35089)},
MRREVIEWER = {John Urbas},
       DOI = {10.1512/iumj.1994.43.43002},
       URL = {http://dx.doi.org/10.1512/iumj.1994.43.43002},
}
\end{document}